\documentclass[11pt,a4paper]{article}
\usepackage[T1]{fontenc}
\usepackage[margin=24mm]{geometry}
\usepackage{amsmath,amssymb,amsthm,mathtools,array,booktabs,longtable,microtype}
\usepackage{tikz}
\usepackage[colorlinks=true,linkcolor=blue,citecolor=blue,urlcolor=blue]{hyperref}
\allowdisplaybreaks
\newtheorem{theorem}{Theorem}[section]
\newtheorem{lemma}[theorem]{Lemma}
\newtheorem{proposition}[theorem]{Proposition}
\newtheorem{corollary}[theorem]{Corollary}
\theoremstyle{definition}
\theoremstyle{remark}\newtheorem{remark}[theorem]{Remark}
\newcommand{\Av}{\operatorname{Av}}
\newcommand{\std}{\operatorname{std}}
\newcommand{\lmin}{\operatorname{lmin}}
\newcommand{\lmax}{\operatorname{lmax}}
\newcommand{\rmin}{\operatorname{rmin}}
\newcommand{\rmax}{\operatorname{rmax}}
\newcommand{\ind}{\boldsymbol 1}

\newcommand{\D}[1]{\ensuremath{\mathrm D_{#1}}}
\newcommand{\W}[1]{\ensuremath{\mathrm W_{#1}}}
\newcommand{\meshgrid}[1]{%
 \path[use as bounding box]
  ([xshift=-.125pt,yshift=-.125pt]0,0) rectangle ([xshift=.125pt,yshift=.125pt]3,3);
 \foreach \x in {0,1,2}\foreach \y in {0,1,2}{
  \pgfmathtruncatemacro{\bb}{mod(floor(#1/(2^(3*\x+\y))),2)}
  \ifnum\bb=1\fill[gray!45](\x,\y)rectangle+(1,1);\fi}
 \foreach \i in {1,2}{
  \draw[line width=.25pt] (\i,0)--(\i,3) (0,\i)--(3,\i);}}
\newcommand{\mesh}[3][.75]{\scalebox{#1}{%
 \begin{tikzpicture}[x=2.3mm,y=2.3mm,baseline=-.5ex]
 \meshgrid{#3}
 \ifnum#2=0\fill(1,1)circle(1.7pt);\fill(2,2)circle(1.7pt);
 \else\fill(1,2)circle(1.7pt);\fill(2,1)circle(1.7pt);\fi\end{tikzpicture}}}
\title{Distributions and Wilf-equivalence of mesh patterns of length two on $123$-avoiding permutations}
\author{Alice L.L. Gao$^{1,2}$, Artem Pyatkin$^3$, Yun Li$^{1}$,\\
 Sergey Kitaev$^4$, and Lu-Xin Zhang$^{1}$}
\date{}
\hypersetup{pdftitle={Mesh patterns of length two on 123-avoiding permutations},pdfauthor={Alice L.L. Gao; Sergey Kitaev; Yun Li; Artem Pyatkin; Lu-Xin Zhang}}
\author{Alice L.L. Gao$^{1}$, Sergey Kitaev$^2$, Yun Li$^{1}$,\\
 Artem Pyatkin$^3$, and Lu-Xin Zhang$^{1}$}
\date{}
\begin{document}
\maketitle
\begin{center}\small
$^1$School of Mathematics and Statistics, Northwestern Polytechnical University,\\ Xi'an, Shaanxi 710072, P.R. China\\
$^2$Department of Mathematics and Statistics, University of Strathclyde,\\ Glasgow G1 1XH, United Kingdom \\
$^3$Sobolev Institute of Mathematics, Koptyug Avenue 4,\\ Novosibirsk 630090, Russia\\
\end{center}
\begin{abstract}
The symmetries of the square reduce the distribution classification of mesh patterns of length two on permutations avoiding a classical pattern of length three to the cases of $123$ and $132$. The $132$ case was settled in earlier work. We complete the classification by showing that the $1024$ mesh patterns of length two form exactly $162$ equidistribution classes and $72$ Wilf-equivalence classes on $123$-avoiding permutations. The proof uses generating functions, marked contractions, a local involution, and exact finite separation. We show that the occurrence multiplicity of a length-two mesh pattern is either unbounded or has maximum \(1\), \(2\), \(3\), or \(4\). We determine the occurrence distributions of all \(472\) patterns of bounded multiplicity, forming \(73\) equidistribution classes. Together with three unbounded classes treated in Section~\ref{sec:distributions}, these account for \(76\) equidistribution classes comprising \(573\) patterns. We also show that recording the number of skew components splits exactly one of the $22$ distribution classes of increasing mesh patterns. A joint refinement of the contraction argument yields a descent-refined Narayana distribution for right big descents. Several of the resulting formulas connect mesh-pattern distributions and avoidance counts with Catalan, Narayana, Motzkin, and Fibonacci numbers.
\end{abstract}

\section{Introduction}
Let $S_n$ denote the set of permutations of $[n]:=\{1,\ldots,n\}$, with $S_0=\{\varepsilon\}$, where $\varepsilon$ is the empty permutation. An \emph{occurrence} of a classical pattern $p=p_1\cdots p_k\in S_k$ in $\pi=\pi_1\cdots\pi_n\in S_n$ is a subsequence $\pi_{i_1}\cdots\pi_{i_k}$ with $i_1<\cdots<i_k$ such that $\pi_{i_a}<\pi_{i_b}$ if and only if $p_a<p_b$ for all $a,b$. We write $\Av_n(p)$ for the set of permutations in $S_n$ with no occurrence of $p$, and set $\Av(p):=\bigcup_{n\geq0}\Av_n(p)$. The \emph{standardization} $\std(w)$ of a sequence $w$ of distinct numbers is the permutation obtained by replacing the $i$-th smallest number by $i$.

Br\"and\'en and Claesson~\cite{BC} introduced mesh patterns to express
permutation statistics as sums of pattern counts. A mesh pattern consists
of a classical pattern and a set of shaded cells that must be empty in
any occurrence; see Section~\ref{sec:notation} for a formal definition. In particular, the two classical patterns of length two each admit $2^9$ shadings. Hilmarsson et al.~\cite{Hilmarsson} initiated the systematic study of avoidance of these patterns, and Kitaev and Zhang~\cite{KZ} began the corresponding study of their distributions. Subsequent work treated infinite families of shadings~\cite{KZZ}, resolved several distribution conjectures~\cite{HZ}, and extended the study to patterns of length three~\cite{LK,LZ,LZ2}. Zhang and Zhao~\cite{ZZ} completed the unrestricted classification in length two, with $105$ equidistribution classes and $46$ Wilf-equivalence classes.

The study of distributions on restricted families includes work on king permutations~\cite{LiZhang} and our recent work on separable permutations~\cite{Separable}, which classifies equidistributed pairs of length-two mesh patterns with the same shading and gives several joint distributions. For permutations avoiding a single classical pattern of length three, the group generated by reversal, complementation, and inversion has two orbits on the forbidden patterns, namely $\{123,321\}$ and $\{132,213,231,312\}$. Applying the same symmetry to both the host permutations and the mesh patterns preserves occurrence counts. Galehenbek et al.~\cite{Galehenbek} obtained $91$ equidistribution classes on $\Av(132)$, so the $123$ case studied in this paper completes the classification of length-two mesh pattern distributions for every forbidden classical pattern of length three. In related work, Qiu and Remmel~\cite{QR} studied \emph{quadrant marked mesh statistics} on $\Av(123)$. 

Let $\mathcal A_n:=\Av_n(123)$ and $\mathcal A:=\Av(123)$.
For a mesh pattern $p$, write $p(\pi)$ for the number of
occurrences of $p$ in $\pi$ and set
\[
 P_{n,p}(q)=\sum_{\pi\in\mathcal A_n}q^{p(\pi)},
 \qquad F_p(z,q)=\sum_{n\geq0}P_{n,p}(q)z^n.
\]
For instance, the descent polynomials on $123$-avoiding permutations studied by Barnabei et al.~\cite{BBS} arise as a particular case of $P_{n,p}(q)$, since descents are occurrences of a length-two mesh pattern (see Section~\ref{sec:joint-descents}).
Two patterns are \emph{equidistributed} on $\mathcal A$ if
their polynomials $P_{n,p}$ agree for every $n\geq0$, and
\emph{Wilf-equivalent} on $\mathcal A$ if their values
$P_{n,p}(0)$ agree for every $n\geq0$.
We write $p_1\sim_W p_2$ if $p_1$ and $p_2$ are
Wilf-equivalent on $\mathcal A$.

A \emph{pointwise identity} for patterns $p_1$ and $p_2$
(resp., on $\mathcal A$) means that $p_1(\pi)=p_2(\pi)$ for
every permutation $\pi$ (resp., every $\pi\in\mathcal A$).
For $k\geq1$, the \emph{joint distribution} of an ordered
tuple $(s_1,\ldots,s_k)$ of statistics on $\mathcal A_n$
records, for each $(a_1,\ldots,a_k)$, the number of
permutations $\pi\in\mathcal A_n$ satisfying
$s_i(\pi)=a_i$ for all $i=1,\ldots,k$.
Two tuples $(s_1,\ldots,s_k)$ and $(s'_1,\ldots,s'_k)$
are \emph{jointly equidistributed} on $\mathcal A$ if
these numbers agree for every $n\geq0$ and every
$(a_1,\ldots,a_k)$.

Tannock and Ulfarsson~\cite{TU} proved that there are $23$ Wilf-equivalence classes on $\Av(231)$, and reversal gives the same result on $\Av(132)$. They also classified coincidences (defined in Section~\ref{sec:notation}) on $\Av(321)$. Complementation transfers those coincidences to $\Av(123)$, where they provide the starting point for our Wilf-classification. Let $D_{123}$ and $W_{123}$ denote the numbers of equidistribution classes and Wilf-equivalence classes, respectively, among all length-two mesh patterns. The following theorem is the main result in this paper.

\begin{theorem}\label{thm:main}
The length-two mesh patterns on $\Av(123)$ form exactly $D_{123}=162$ equidistribution classes and $W_{123}=72$ Wilf-equivalence classes. Tables~\ref{tab:distribution} and~\ref{tab:wilf} specify all classes.
\end{theorem}

Table~\ref{tab:ambient-comparison} compares the results in Theorem~\ref{thm:main} with all classifications of length-two mesh patterns on other permutation families known to us.

\begin{table}[htbp]
\centering\small
\setlength{\tabcolsep}{7pt}
\renewcommand{\arraystretch}{1.12}
\begin{tabular}{@{}lrrl@{}}
\toprule
Host class & Equidistribution classes & Wilf classes & Sources\\
\midrule
All permutations & $105$ & $46$ & \cite{ZZ}\\
$132$-avoiding & $91$ & $23$ & \cite{Galehenbek,TU}\\
Layered & $35$ & $11$ & \cite[Table~3]{Layered}\\
Alternating, both orientations & $203$ & $89$ & \cite{Alternating,RestrictedWilf}\\
Involutions & $287$ & $136$ & \cite{Involutions,RestrictedWilf}\\
King permutations & $143$ & $69$ & \cite{King,RestrictedWilf}\\
Set-partition permutations & $403$ & $106$ & \cite{Bell,RestrictedWilf}\\
Separable permutations & $103$ & $40$ & \cite{SeparableFull}\\
\midrule
\textbf{123-avoiding} & \textbf{162} & \textbf{72} & Theorem~\ref{thm:main}\\
\bottomrule
\end{tabular}
\caption{Classifications of length-two mesh patterns on different permutation families.}
\label{tab:ambient-comparison}
\end{table}

The distributional reductions are as follows. Each line counts blocks in the transitive closure of all relations admitted up to that line.
\begin{center}\small
\begin{tabular}{lr}\toprule
Relations admitted & Blocks\\\midrule
The four square symmetries preserving $123$&336\\
Diagonal shading equivalences in Lemma~\ref{lem:forced} &192\\
The four families in Table~\ref{tab:universal}&183\\
The two identities in Lemma~\ref{lem:separator}&181\\
The comparisons in Section~\ref{sec:distributions}&162\\\bottomrule
\end{tabular}
\end{center}
For avoidance, combining these distributional classes with the known coincidence classes in~\cite{TU} leaves $75$ blocks. Section~\ref{sec:wilf} provides the three additional comparisons. Distinct distribution classes are separated at lengths at most $6$, and distinct Wilf-classes at lengths at most $7$. The corresponding integer certificates are included in the class tables (Tables~\ref{tab:distribution} and~\ref{tab:wilf}). Section~\ref{sec:refinements} gives a joint classification for the increasing patterns and establishes connections with the Online Encyclopedia of Integer Sequences (OEIS) \cite{OEIS}. Among the explicit formulas are a fourfold {\em Catalan convolution} for a Wilf class, a {\em Narayana distribution} for occurrence counts, and avoidance sequences given by shifted {\em Motzkin numbers} and odd-index {\em Fibonacci numbers}. We also refine a contraction equidistribution jointly with descents and an endpoint indicator, obtaining joint refinements and short alternative proofs of the big-descent and right-big-descent distributions in~\cite{ERZ}.

Several of the comparisons used in the classification yield explicit occurrence generating functions. In particular, the two series in Corollary~\ref{cor:lastdist} distinguish the distributions within $\mathrm W_{31}$ despite their common avoidance series. Theorem~\ref{thm:bounded} classifies the bounded patterns. The indicator series referenced in Section~\ref{sec:bounded} and the uniform formula in Section~\ref{app:bounded} determine the distributions of all $73$ bounded classes. Together with the three unbounded classes \D{2}, \D{4} and \D{69}, this gives formulas for $76$ classes comprising $573$ patterns. The following guide lists the $29$ classes ($424$ patterns) for which we also give closed forms for $F_p(z,q)$.
\begin{center}
\small
\begin{tabular}{@{}lll@{}}
\toprule
Distribution classes & Statistic or method & Reference\\
\midrule
\D{2}, \D{4} & Dyck paths & Propositions~\ref{prop:narayana} and~\ref{prop:ballot}\\
\D{8}, \D{11}, \D{16}--\D{19}, \D{21}, \D{22}, \D{102} & Indicators & Table~\ref{tab:indicators}\\
\D{69} & Marked contractions & Proposition~\ref{prop:bonds}\\
\D{73} & Record entries & Section~\ref{app:bounded}\\
\D{148} & Local reflection & Proposition~\ref{prop:local}\\
\D{96}, \D{117} & Final Wilf comparison & Corollary~\ref{cor:lastdist}\\
\D{153} & Fibonacci numbers & Section~\ref{sec:oeis}\\
\D{15}, \D{47}, \D{82}, \D{94}, \D{104}, \D{118}, & Further indicators & Table~\ref{tab:more-indicators}\\
\D{122}, \D{123}, \D{125}--\D{127}, \D{157} & &\\
\bottomrule
\end{tabular}
\end{center}
Section~\ref{app:descent-series} also gives a uniform finite coefficient formula for every increasing pattern, with descents recorded.

\section{Preliminaries}\label{sec:notation}
The class $\mathcal A_n$ is counted by the Catalan number
$C_n=\frac1{n+1}\binom{2n}{n}$, with generating function
$C=\sum_{n\geq0}C_nz^n=1+zC^2$.
In this paper, we also use $C(x)$, obtained from $C$ by
replacing $z$ with $x$. The {\em skew sum} $\alpha\ominus\beta$ places $\alpha$ above and to the left of $\beta$, preserving the internal orders of both blocks. For example, $213\ominus 12=43512$.  A {\em proper skew cut} is a decomposition $\pi=\alpha\ominus\beta$ with both blocks nonempty.

A {\em mesh pattern} of length $k$ is a pair $(\tau,R)$ with $\tau\in S_k$ and $R\subseteq\{0,\ldots,k\}^2$. An occurrence is a subsequence order-isomorphic to $\tau$ whose position and value gaps contain no points in the cells indexed by $R$. A mesh pattern is usually represented graphically by plotting the
points $(i,\tau_i)$ on a square grid and shading the cells
corresponding to $R$.  For length two, encode shading by
\[
 m(R)=\sum_{(x,y)\in R}2^{3x+y},\qquad
 A_m=(12,R_m),\quad B_m=(21,R_m),\qquad0\leq m<512.
\]
Thus the bit convention is column by column, from bottom to top. For example, if $\tau=12$ and $R=\{(0,1),(0,2),(1,2)\}$,
then we obtain the pattern $A_{38}=\vcenter{\hbox{\mesh{0}{38}}}$.  Appendix~\ref{app:catalogue} gives the full catalogue of shadings.

Patterns $p_1$ and $p_2$ are \emph{coincident} if
$\Av(p_1)=\Av(p_2)$, and \emph{coincident on $\mathcal A$}
if $\Av(p_1)\cap\mathcal A=\Av(p_2)\cap\mathcal A$.
Clearly, coincidence implies coincidence on $\mathcal A$,
but the converse is not necessarily true.
For example, by Lemma~\ref{lem:forced} the eight mesh patterns $(12,R)$ with
$R\subseteq\{(0,0),(1,1),(2,2)\}$ are coincident on
$\mathcal A$, since every occurrence of $12$ in a
$123$-avoiding permutation necessarily has all three
cells $(0,0)$, $(1,1)$, and $(2,2)$ empty.
However, these eight patterns are not all coincident on
the set of all permutations: for instance, the permutation
$123$ contains $A_0=\vcenter{\hbox{\mesh{0}{0}}}$
but avoids $A_{273}=\vcenter{\hbox{\mesh{0}{273}}}$.

An entry in a permutation $\pi$ is a left-to-right minimum (resp., maximum) if it is smaller (resp., larger) than every entry to its left. Right-to-left minima and maxima are defined by comparing with the entries to the right. We write $\lmin(\pi)$, $\lmax(\pi)$, $\rmin(\pi)$, and $\rmax(\pi)$ for these four counts, respectively, and set them to zero on $\varepsilon$. For a condition $E$, write $\ind_E=1$ if $E$ holds and $\ind_E=0$ otherwise. 

\subsection{The available symmetries}
For a permutation $\pi=\pi_1\pi_2\cdots\pi_n$, its
\emph{reverse} is $r(\pi)=\pi_n\cdots\pi_2\pi_1$, its
\emph{complement} is $c(\pi)=(n+1-\pi_1)\cdots(n+1-\pi_n)$,
and its \emph{inverse} is $i(\pi)=\pi^{-1}$, defined by
$(\pi^{-1})_{\pi_j}=j$ for $1\leq j\leq n$.
For a mesh pattern of length two, reverse, complement and
inverse act on the underlying permutation as above and on
the shaded cells according to
\[
 r:(x,y)\mapsto(2-x,y),\qquad
 c:(x,y)\mapsto(x,2-y),\qquad
 i:(x,y)\mapsto(y,x).
\]
The subgroup $G=\{1,i,rc,rci\}$ preserves the pattern $123$
and hence induces equidistributions on $\mathcal A$.
Moreover, each element of $G$ preserves both underlying
permutations $12$ and $21$.
Reverse and complement, when applied separately, map
$\mathcal A$ to $\Av(321)$ and hence are not symmetries
of $\mathcal A$. They may, however, be applied to
pointwise identities valid on \emph{all} permutations.

\begin{lemma}\label{lem:forced}
Two increasing mesh patterns of length two with identical shading outside
the cells $(0,0),(1,1),(2,2)$ have identical occurrences in every
$123$-avoiding permutation.
\end{lemma}
\begin{proof}
Fix an increasing pair in a $123$-avoiding permutation. A point in
$(0,0)$, $(1,1)$, or $(2,2)$ would extend the pair to an occurrence of
$123$ as its first, middle, or last entry, respectively. Thus all three
cells are empty, and changing their shading leaves the set of occurrences
unchanged.
\end{proof}

By Lemma~\ref{lem:forced}, when $\tau=12$ in a mesh pattern,
we may reduce its shading by leaving the three diagonal cells
unshaded. To distinguish two mesh patterns with $\tau=12$
and different reduced shadings, insert a third point into
the plot of the permutation $12$ in a cell shaded by exactly
one of the patterns. The resulting permutation of length
three avoids $123$, since the chosen cell is off the diagonal,
and the originally selected pair of elements is an occurrence
of exactly one of the two patterns. The same construction
distinguishes any two distinct shadings of $21$, since every
permutation of length three containing a decreasing pair
avoids $123$. Finally, the permutation $12$ distinguishes
every increasing mesh pattern from every decreasing one.

Consequently, equality of occurrence sets on $\mathcal A$
gives exactly $2^6+2^9=576$ classes. The action of $G$ on
these classes has $192$ orbits, of which $24$ are increasing
and $168$ are decreasing. On the original set of $1024$
mesh patterns, Burnside's lemma gives
$(1024+128+64+128)/4=336$ orbits, listed in the table in Appendix~\ref{app:orbits}.

\subsection{Universal identities}
The standard pointwise identities in Table~\ref{tab:universal} are useful on any host class, in particular, on $132$-avoiding permutations; compare the collection in~\cite[Theorem 3.1]{Galehenbek}.  In the first row, fix an entry with a smaller predecessor; the number of choices here is clearly $|\pi|-\lmin(\pi)$. The four encodings select its first, smallest, largest, and last smaller predecessor, respectively. The last row makes the same selections with the upper entry required to be a right-to-left maximum. 

In the second row, the encodings $120,360,456$ fix a nonfinal right-to-left minimum as lower entry and select its successor, the largest entry to its right, or the final entry, respectively. The encodings $195,201,210,216$ fix a right-to-left minimum other than $1$ as upper entry and select its first, smallest, largest, or last smaller predecessor. In either case,  the number of choices here is clearly $\rmin(\pi)-1$.

In the third row, the encodings $121,217,361,457$ fix $1$ as lower entry and select the first, smallest, largest, or last entry to its right. The encodings $451,466,472$ fix the final entry as upper entry and select its first, largest, or last smaller predecessor. All eight square images give identities on arbitrary permutations and hence on $\mathcal A$.

\begin{table}[t]
\centering\small
\begin{tabular}{p{75mm}p{76mm}}\toprule
Increasing encodings with equal counts & Common statistic on a nonempty permutation\\\midrule
$3,9,18,24$&$|\pi|-\lmin(\pi)$\\
$120,195,201,210,216,360,456$&$\rmin(\pi)-1$\\
$121,217,361,451,457,466,472$&$\ind_{\pi_{|\pi|}\ne1}$\\
$259,265,274,280$& Number of right-to-left maxima that are not left-to-right minima\\\bottomrule
\end{tabular}
\caption{Pointwise identities valid on every permutation.}\label{tab:universal}
\end{table}

We shall also use two further universal identities, proved here directly.

\begin{lemma}\label{lem:separator}
On every permutation $\pi$, $B_{315}(\pi)=B_{363}(\pi)=B_{435}(\pi)=B_{483}(\pi)$ and
$B_{319}(\pi)=B_{367}(\pi)=B_{439}(\pi)=B_{487}(\pi)$.
\end{lemma}

\begin{proof}
The two rows below correspond to the two identities in the statement.
\[
\begin{array}{cccc}
B_{315}=\vcenter{\hbox{\mesh{1}{315}}} &
B_{363}=\vcenter{\hbox{\mesh{1}{363}}} &
B_{435}=\vcenter{\hbox{\mesh{1}{435}}} &
B_{483}=\vcenter{\hbox{\mesh{1}{483}}} \\[3pt]
B_{319}=\vcenter{\hbox{\mesh{1}{319}}} &
B_{367}=\vcenter{\hbox{\mesh{1}{367}}} &
B_{439}=\vcenter{\hbox{\mesh{1}{439}}} &
B_{487}=\vcenter{\hbox{\mesh{1}{487}}}
\end{array}
\]
Write $a>b$ for the selected entries in order of position. In the first
row, the four patterns share the shaded cells $(0,0),(0,1),(1,2),(2,2)$.
These require $a$ to be both a left-to-right minimum and a right-to-left maximum.

Fix any nonfinal entry $a$ with these properties. For $B_{315}$, the
remaining shading forbids entries between $a$ and $b$ in position, so
$b$ is the entry immediately following $a$. For $B_{363}$, it forbids
values below $b$ to the right of $a$, so $b=1$. For $B_{435}$, it
forbids values strictly between $b$ and $a$ to the right of $a$, so
$b=a-1$. Finally, for $B_{483}$, it forbids entries after $b$, so $b$
is the final entry. Each choice exists and satisfies the corresponding
shading. Thus each pattern counts every such $a$ exactly once.

In each column the lower pattern adds the shaded cell $(0,2)$ requiring $a$ to be the leftmost entry. As $a$ also exceeds
every entry to its right, all four counts in the second row equal
$\ind_{|\pi|\geq 2,\,\pi_1=|\pi|}$.
\end{proof}

\section{The additional equidistributions}\label{sec:distributions}
This section proves the remaining comparisons for the distribution classification.

\subsection{A Dyck-path encoding and two Catalan distributions}
A \emph{Dyck path} of semilength $n$ is a lattice path from $(0,0)$ to $(2n,0)$ that uses up-steps $U=(1,1)$ and down-steps $D=(1,-1)$ and stays on or above the horizontal axis.
We recall an explicit encoding to fix the statistics being used. Write a nonempty member of $\mathcal A$ as
\[
                 \pi=m_1w_1m_2w_2\cdots m_rw_r,
                 \qquad m_1>m_2>\cdots>m_r=1,
\]
where the $m_j$ are its successive left-to-right minima. The entries in $w_1w_2\cdots w_r$ form a decreasing sequence: an increasing pair of non-minima, together with an earlier smaller entry, would form $123$. Associate the path
\begin{equation}\label{eq:dyck}
 U^{n-m_1+1}D^{|w_1|+1}
 U^{m_1-m_2}D^{|w_2|+1}\cdots
 U^{m_{r-1}-m_r}D^{|w_r|+1}.
\end{equation}
It is a Dyck path of semilength $n$. Conversely, its up-run lengths recover the minima and its down-run lengths recover the block lengths; filling the remaining positions in decreasing order recovers $\pi$. The nonnegativity inequalities for the path say exactly that each filled entry is larger than the current minimum. Thus~\eqref{eq:dyck} is a bijection. It sends $\lmin(\pi)$ to the number of peaks and $n-\pi_1+1$ to the length of the initial ascent.

\begin{proposition}\label{prop:narayana}
The patterns $A_2=\vcenter{\hbox{\mesh{0}{2}}}$ and $B_{15}=\vcenter{\hbox{\mesh{1}{15}}}$ have common generating function
\[
 N(z,q)=\frac{2}{1-(1-q)z+\sqrt{(1-(1-q)z)^2-4qz}},
\]
which is the Narayana distribution shifted down by one.
\end{proposition}
\begin{proof}
For each entry $b$ that is not a left-to-right minimum, the first earlier entry smaller than $b$ is its unique (because of $123$-avoidance) partner in $A_2$. The forced cell $(0,0)$ rules out an earlier entry below the chosen lower entry. Hence $A_2(\pi)=n-\lmin(\pi)$. On every nonempty permutation, $B_{15}(\pi)=\lmin(\pi)-1$: its first selected entry is $\pi_1$, and its second is any later left-to-right minimum.

Under the bijection~\eqref{eq:dyck}, $\lmin(\pi)$ equals the number $r$ of peaks in the corresponding Dyck path. The number of paths of semilength $n$ with $r$ peaks is the Narayana number $\frac1n\binom nr\binom n{r-1}$~\cite[Section~6.1]{Deutsch}. By symmetry under $r\mapsto n+1-r$, the two occurrence counts $n-r$ and $r-1$ have the same distribution. Thus, for $n\geq1$, their common distribution polynomial is the Narayana polynomial with exponent $k=r-1$:
\[
 P_n(q)=\sum_{k=0}^{n-1}\frac1n\binom nk\binom n{k+1}q^k.
\]
Define $N(z,q)=1+\sum_{n\geq1}P_n(q)z^n$, where the constant term counts the empty path. To derive a recurrence, first give each peak weight $q$ and denote the resulting Dyck-path series by $K(z,q)$. A nonempty path with $r$ peaks contributes $z^nq^r$ to $K(z,q)$ and $z^nq^{r-1}$ to $N(z,q)$, so $K(z,q)-1=q(N(z,q)-1)$.

Decompose a nonempty path at its first return as $UXDY$. If $X$ is empty, the initial component $UD$ contributes $zq$ to $K(z,q)$. If $X$ is nonempty, enclosing it creates no new peak, so these components contribute $z(K(z,q)-1)$. The suffix $Y$ is arbitrary and contributes $K(z,q)$. Thus $K(z,q)-1=z(q+K(z,q)-1)K(z,q)$. Substituting $K(z,q)-1=q(N(z,q)-1)$ and cancelling the common factor $q$ gives
\begin{equation}\label{eq:narayana}
 N(z,q)=1+zN(z,q)\bigl(1-q+qN(z,q)\bigr),\qquad N(0,q)=1.
\end{equation}
Solving the quadratic and choosing the root with constant term $1$ gives the stated formula.
\end{proof}

\begin{proposition}\label{prop:ballot}
The patterns $A_6=\vcenter{\hbox{\mesh{0}{6}}}$, $A_{10}=\vcenter{\hbox{\mesh{0}{10}}}$, and $B_{283}=\vcenter{\hbox{\mesh{1}{283}}}$ have the common generating function
\begin{equation}\label{eq:ballot}
1+\frac{zC}{1-qzC}.
\end{equation}
\end{proposition}
\begin{proof}
For $A_6$, the shading and $123$-avoidance together force the first selected entry to be $\pi_1$. Every larger entry to its right is a partner, so $A_6(\pi)=n-\pi_1$. By~\eqref{eq:dyck}, this is one less than the length of the initial ascent. Dyck paths with initial ascent of length $h\geq1$ have generating function $(zC)^h$, since the matching down-steps leave $h$ arbitrary Dyck subpaths. Summing $q^{h-1}(zC)^h$ over $h\geq1$ and adding the empty path gives~\eqref{eq:ballot} for $A_6$.

At each proper skew cut, every entry to the left exceeds every entry to the right. Take the first selected entry to be the minimum of the left part and the second to be the first entry of the right part. The shading of $B_{283}$ gives exactly these conditions, so on a nonempty permutation $B_{283}$ counts the number of skew-indecomposable components minus one. Let $I$ be the generating function for nonempty skew-indecomposable $123$-avoiding permutations. Since $\mathcal A$ is closed under skew sum and each nonempty member decomposes uniquely into its first skew component followed by an arbitrary member of $\mathcal A$, we have $C-1=IC$. Using $C=1+zC^2$, we obtain $I=(C-1)/C=zC$. A sequence of $k\geq1$ components contributes $q^{k-1}(zC)^k$, so summing over $k$ and adding the empty permutation again gives~\eqref{eq:ballot}.

For $A_{10}$, an entry $b$ is the upper entry of an occurrence precisely when it has a unique smaller entry $a$ to its left. Indeed, for the pair $(a,b)$, the shading excludes points in cells $(0,1)$ and $(1,0)$, and $123$-avoidance excludes points in $(0,0)$ and $(1,1)$. Together these four cells account for every other smaller entry to the left of $b$. Conversely, if $a$ is unique, the two shaded cells are empty.

Let $d$ be the length of the initial decreasing run of the parent permutation, with $d=0$ for the empty permutation. Inserting a new maximum after $k$ entries preserves $123$-avoidance precisely when those $k$ entries are decreasing, so the allowed gaps are $0\leq k\leq d$. Insertion preserves the smaller predecessors of every old entry. The new maximum has exactly $k$ smaller predecessors and hence contributes one occurrence precisely when $k=1$. For $k=0$ the new initial decreasing run has length $d+1$, and for $1\leq k\leq d$ it has length $k$.

Let $H_d(z,q)$ count parents with initial decreasing run of length $d$, with $z$ marking length and $q$ marking occurrences. Set
\[
 G(z,q,u)=\sum_{d\geq0}H_d(z,q)u^d,\qquad F(z,q)=G(z,q,1).
\]
Gap $0$ contributes $zuG(z,q,u)$. For a fixed $d\geq1$, the positive gaps contribute
\[
 zH_d(z,q)\bigl(qu+u^2+\cdots+u^d\bigr)
 =zuH_d(z,q)\left(q-1+\frac{1-u^d}{1-u}\right).
\]
Since $H_0(z,q)=1$, summing $(q-1)zuH_d(z,q)$ over nonempty parents gives $(q-1)zu(F(z,q)-1)$. For the remaining sum, we have
\[
 \frac{zu}{1-u}\sum_{d\geq1}H_d(z,q)(1-u^d)
 =\frac{zu}{1-u}\bigl(F(z,q)-G(z,q,u)\bigr).
\]
Every nonempty permutation arises uniquely by inserting its maximum. Adding the empty permutation therefore gives
\[
 G(z,q,u)=1+zuG(z,q,u)+(q-1)zu(F(z,q)-1)
          +\frac{zu}{1-u}\bigl(F(z,q)-G(z,q,u)\bigr).
\]
After multiplication by $1-u$ and collection of terms, the coefficient of $G(z,q,u)$ is $1-u+zu^2$. It vanishes at $u=C$ since $C=1+zC^2$. This substitution is valid because each coefficient of $z^n$ in $G(z,q,u)$ is a polynomial in $u$. Using $C-1=zC^2$, the remaining equation simplifies to
\[
 \bigl(1+(1-q)(C-1)\bigr)(F(z,q)-1)=C-1,
\]
so $F(z,q)=1+zC/(1-qzC)$, as required.
\end{proof}

\subsection{Patterns occurring at most once}\label{sec:indicators}
For a mesh pattern $p$, let $T_p$ be the generating function for members of $\mathcal A$ containing $p$.
\begin{proposition}\label{prop:indicators}
 All patterns in a row of Table~\ref{tab:indicators} are equidistributed and occur at most once. For each such pattern $p$, the occurrence series is $F_p(z,q)=C+(q-1)T_p$, with $T_p$ given in the last column.
\end{proposition}
\begin{table}[ht]
\centering\small
\begin{tabular}{lll}\toprule
Increasing pattern&Decreasing patterns&Containing series $T_p$\\\midrule
$A_{38}$&$B_{63},B_{317}$&$(1-z)C-1$\\[2pt]
$A_{46}$&$B_{191},B_{319}$&$z(C-1)$\\[2pt]
$A_{102}$&$B_{127},B_{351}$&$z^2/(1-z)^2$\\[2pt]
$A_{106}$&$B_{379}$&$z^2C/(1-z)$\\[2pt]
$A_{108}$&$B_{381}$&$z^2/(1-2z)$\\[2pt]
$A_{110}$&$B_{255},B_{383}$&$z^2/(1-z)$\\[2pt]
$A_{174}$&$B_{447},B_{495}$&$z^2C$\\[2pt]
$A_{238}$&$B_{511}$&$z^2$\\[2pt]
---&$B_{123},B_{287}$&$z(C-1)/(1-z)$\\\bottomrule
\end{tabular}
\caption{The nine comparisons for indicator statistics.}\label{tab:indicators}
\end{table}
\begin{proof}
We describe the containing permutations. All unspecified permutations below avoid $123$, and decreasing strings may be empty.

For $A_{38}=\vcenter{\hbox{\mesh[.6]{0}{38}}}$, an occurrence must begin with $\pi_1$, and its unique partner, if one exists, is the first entry to its right that exceeds $\pi_1$. Thus $\pi\in\mathcal A_n$ contains $A_{38}$ if and only if $\pi_1\ne n$. For $n\geq2$, this gives $C_n-C_{n-1}$ such permutations, since deleting the initial $n$ from a permutation in $\mathcal A_n$ beginning with $n$ gives a bijection with $\mathcal A_{n-1}$. The pattern $B_{63}=\vcenter{\hbox{\mesh[.6]{1}{63}}}$ occurs exactly when $\pi$ begins with a descent. If $\pi\in\mathcal A_n$ begins with an ascent, then $\pi_2=n$, since a later $n$ would complete an occurrence of $123$. Deleting this $n$ gives a bijection with $\mathcal A_{n-1}$, whose inverse inserts $n$ in the second position. Hence $C_n-C_{n-1}$ permutations in $\mathcal A_n$ begin with a descent. For $B_{317}=\vcenter{\hbox{\mesh[.6]{1}{317}}}$, the maximum must be followed immediately by a new left-to-right minimum. Inserting $n$ in a parent with decreasing prefix length $d$ gives this event in precisely the $d$ gaps $k<d$. Since each parent in $\mathcal A_{n-1}$ has exactly one failing insertion gap, namely $k=d$, exactly $C_{n-1}$ permutations in $\mathcal A_n$ avoid the pattern, and the remaining $C_n-C_{n-1}$ contain it.

The pattern $A_{46}=\vcenter{\hbox{\mesh[.6]{0}{46}}}$ tests an initial ascent. For $B_{191}=\vcenter{\hbox{\mesh[.6]{1}{191}}}$, the first two entries are decreasing and consecutive in value. Contracting this decreasing pair, or inflating the first entry of an arbitrary shorter permutation, gives $C_{n-1}$ possibilities for $n\geq2$. Finally, $B_{319}=\vcenter{\hbox{\mesh[.6]{1}{319}}}$ tests $\pi_1=n$ when $n\geq2$. This proves the second row.

For $A_{102}=\vcenter{\hbox{\mesh[.6]{0}{102}}}$ the containing permutation, for each $1\leq a<n$, is $a(a-1)\cdots1n(n-1)\cdots(a+1)$. For $B_{127}=\vcenter{\hbox{\mesh[.6]{1}{127}}}$ it is $a\,1\,D$, where $2\leq a\leq n$ and $D$ is the decreasing arrangement of the remaining values. For $B_{351}=\vcenter{\hbox{\mesh[.6]{1}{351}}}$ it is
$an(n-1)\cdots(a+1)1(a-1)\cdots2$, for $2\leq a\leq n$. Each pattern thus has $n-1$ containers of length $n\geq2$.

For $A_{106}=\vcenter{\hbox{\mesh[.6]{0}{106}}}$ a container is $L1b(b-1)\cdots2$, for $2\leq b\leq n$,
where $L$ uses $b+1,\ldots,n$. For $B_{379}=\vcenter{\hbox{\mesh[.6]{1}{379}}}$ it is $Lb1(b-1)\cdots2$.  Both forms give $\sum_{b=2}^n C_{n-b}$ containers, hence $z^2C/(1-z)$.

The containers for $A_{108}=\vcenter{\hbox{\mesh[.6]{0}{108}}}$ and $B_{381}=\vcenter{\hbox{\mesh[.6]{1}{381}}}$ have respective forms $L\,1n\,R$ and $L\,n1\,R$, where $L$ and $R$ are decreasing and partition the values $2,\ldots,n-1$. Every subset assigned to $L$ is allowed. Both counts are $2^{n-2}$.

At each length $n\geq2$, the patterns $A_{110}=\vcenter{\hbox{\mesh[.6]{0}{110}}}$, $B_{255}=\vcenter{\hbox{\mesh[.6]{1}{255}}}$ and $B_{383}=\vcenter{\hbox{\mesh[.6]{1}{383}}}$ have one container each, namely $1n(n-1)\cdots2$, $21n(n-1)\cdots3$ and $n1(n-1)\cdots2$, respectively.

The containers for $A_{174}=\vcenter{\hbox{\mesh[.6]{0}{174}}}$, $B_{447}=\vcenter{\hbox{\mesh[.6]{1}{447}}}$ and $B_{495}=\vcenter{\hbox{\mesh[.6]{1}{495}}}$ have respective forms $(n-1)n\sigma$, $n(n-1)\sigma$ and $n\sigma1$, with $\sigma\in\mathcal A_{n-2}$ on the remaining values.

For $A_{238}=\vcenter{\hbox{\mesh[.6]{0}{238}}}$ and $B_{511}=\vcenter{\hbox{\mesh[.6]{1}{511}}}$, all nine cells are empty, by Lemma~\ref{lem:forced} in the increasing case. Thus each has just one container, its underlying permutation of length two.

For $B_{123}=\vcenter{\hbox{\mesh[.6]{1}{123}}}$, the entry immediately preceding $1$ is a left-to-right minimum. Write it as $a\geq2$. Every container has a unique form
\begin{equation}\label{eq:Eform}
            L\,a1\,H\,(a-1)(a-2)\cdots2,
\end{equation}
where $L,H$ use all values greater than $a$, and $H$ is decreasing. Deleting $1,2,\ldots,a-1$ and standardizing gives an arbitrary nonempty member $\tau=\std(LaH)$ of $\mathcal A$. Conversely, inflate its minimum to $a1$ and append the displayed low decreasing string. The suffix after a minimum in a $123$-avoider is decreasing, so this is a bijection. For fixed $a$ with $2\leq a\leq n$, the permutation $\tau$ has length $n-a+1$, giving $C_{n-a+1}$ choices. Thus the number of containers of length $n$ is $\sum_{a=2}^n C_{n-a+1}$.

For $B_{287}=\vcenter{\hbox{\mesh[.6]{1}{287}}}$ the container is $an(n-1)\cdots(a+1)\sigma$, for $2\leq a\leq n$, where $\sigma$ is any member of $\mathcal A_{a-1}$ on $1,\ldots,a-1$. For fixed $a$ there are $C_{a-1}$ choices for $\sigma$. Thus the number of containers of length $n$ is $\sum_{a=2}^n C_{a-1}$, as for $B_{123}$. In every form above the selected pair is unique, proving the indicator assertion as well.
\end{proof}

\subsection{Marked contractions}

\begin{proposition}\label{prop:bonds}
The patterns $B_{59}=\vcenter{\hbox{\mesh{1}{59}}}$ and
$B_{186}=\vcenter{\hbox{\mesh{1}{186}}}$ are equidistributed, with common series
\begin{equation}\label{eq:bonds}
                    C\!\left(\frac{z}{1-(q-1)z}\right).
\end{equation}
More explicitly, for $n\geq1$ and $0\leq k<n$, their $k$th binomial moments are
\begin{equation}\label{eq:binomial}
 \sum_{\pi\in\mathcal A_n}\binom{B_{59}(\pi)}k
 =\sum_{\pi\in\mathcal A_n}\binom{B_{186}(\pi)}k
 =\binom{n-1}k C_{n-k}.
\end{equation}
\end{proposition}

\begin{proof}
The pattern $B_{59}$ counts adjacent pairs of left-to-right minima. Mark $k$ such pairs and delete their upper entries. The deleted values form a $k$-subset $\Delta$ of $\{2,\ldots,n\}$, and the remaining standardized permutation belongs to $\mathcal A_{n-k}$. Conversely, restore the undeleted values and insert the elements of $\Delta$ in increasing order, placing each immediately before the first smaller entry and marking the new adjacent pair. Such an entry exists because $1\notin\Delta$.

For example, take $n=7$, $\Delta=\{3,4,6\}$, and the standardized permutation $4312$. The undeleted values are $1,2,5,7$, so restoring their original labels gives $7512$. Inserting $3$, then $4$, then $6$ gives
\[
 7512 \xrightarrow{\,3\,} 75312
      \xrightarrow{\,4\,} 754312
      \xrightarrow{\,6\,} 7654312.
\]
The marked pairs, in order of insertion, are $(3,1)$, $(4,3)$, and $(6,5)$. The first two form the chain $4,3,1$. Deleting the upper entries of all three marked pairs recovers $7512$, which standardizes to $4312$.

Each insertion preserves avoidance: all earlier entries are larger than the inserted entry; any increasing pair of later entries larger than it would already form $123$ with the immediately following smaller entry. The insertion and deletion procedures are inverse, including when marked pairs form a chain. This proves the first equality with the right-hand side.

The pattern $B_{186}$ counts adjacent descending bonds $a(a-1)$. Mark $k$ such bonds and record the set $S$ of their positions, where $i\in S$ means that the bond between positions $i$ and $i+1$ is marked. Cut at every unmarked gap. Each resulting block is a decreasing string of consecutive values. Contracting each block to one entry and standardizing gives a permutation $\sigma\in\mathcal A_{n-k}$. We retain both $\sigma$ and $S$. For example, in $54321$ the choices $S=\{1,2\}$ and $S=\{1,3\}$ give the blocks $543|2|1$ and $54|32|1$, respectively. Both contract to $321$, but their recorded positions distinguish them.

Conversely, take any $\sigma\in\mathcal A_{n-k}$ and any $k$-subset $S$ of the $n-1$ gaps. Cutting at the gaps outside $S$ determines the block lengths. Expand each entry of $\sigma$ to a decreasing block of the prescribed length using consecutive values, assigning the smallest values to the block for entry $1$, the next smallest to the block for entry $2$, and so on. Mark every gap within a block. This recovers the marked permutation uniquely. It avoids $123$ because an increasing triple would have to use three distinct blocks and would therefore give an increasing triple in $\sigma$. Thus each $\sigma$ gives exactly $\binom{n-1}{k}$ marked permutations, proving~\eqref{eq:binomial}.

For example, take $\sigma=3412$ and $S=\{2,3,5\}$. The restored permutation has length seven. Cutting at gaps $1,4,6$ gives block lengths $1,3,2,1$. The entry $1$ of $\sigma$ receives the two smallest values in decreasing order, giving $21$. The entries $2$ and $3$ receive the singletons $3$ and $4$, respectively, and the entry $4$ receives $765$. Reading the blocks in the order prescribed by $\sigma$ gives $4\mid765\mid21\mid3$, hence the permutation $4765213$ with marked bonds $(7,6)$, $(6,5)$, and $(2,1)$.

Fix $p\in\{B_{59},B_{186}\}$ and $n\geq1$. Both patterns count adjacent pairs, so $p(\pi)\leq n-1$. Expanding $q^{p(\pi)}=(1+(q-1))^{p(\pi)}$ by the binomial theorem and summing over $\mathcal A_n$ gives
\[
 \sum_{\pi\in\mathcal A_n}q^{p(\pi)}
 =\sum_{k=0}^{n-1}(q-1)^k
      \sum_{\pi\in\mathcal A_n}\binom{p(\pi)}{k}
 =\sum_{k=0}^{n-1}\binom{n-1}{k}C_{n-k}(q-1)^k,
\]
where the last equality follows from~\eqref{eq:binomial}. To obtain the common generating function, multiply by $z^n$, sum over $n\geq1$, and add $1$ for the empty permutation. Setting $m=n-k$ changes the range $n\geq1$, $0\leq k<n$ to $m\geq1$, $k\geq0$. Thus the series becomes
\[
 \begin{aligned}
 1+\sum_{n\geq1}z^n\sum_{k=0}^{n-1}\binom{n-1}{k}C_{n-k}(q-1)^k
 &=1+\sum_{m\geq1}C_m z^m
       \sum_{k\geq0}\binom{m+k-1}{k}\bigl((q-1)z\bigr)^k\\
 &=1+\sum_{m\geq1}C_m\left(\frac{z}{1-(q-1)z}\right)^m .
 \end{aligned}
\]
The second equality uses the binomial series $\sum_{k\geq0}\binom{m+k-1}{k}x^k=(1-x)^{-m}$. Since $C(x)=\sum_{m\geq0}C_m x^m$ and $C_0=1$, the last expression is~\eqref{eq:bonds}.
\end{proof}

\subsection{A local reflection}

\begin{proposition}\label{prop:local}
The patterns $B_{311}=\vcenter{\hbox{\mesh{1}{311}}}$ and
$B_{359}=\vcenter{\hbox{\mesh{1}{359}}}$ are equidistributed, with common series
\begin{equation}\label{eq:local}
 C+(q-1)z^2C+(q^2-1)z\bigl((1-z)C-1\bigr).
\end{equation}
\end{proposition}

\begin{proof}
Both statistics vanish unless the first entry is $n$. If $\pi=n\tau$ with a nonempty tail, their values are $\lmax(\tau)$ and $\rmin(\tau)$, respectively. Reverse-complementing the tail interchanges these two record statistics, preserves $123$-avoidance, and is an involution. Leave permutations not starting with $n$ fixed. This proves the equidistribution.

Start with $C$, which counts every permutation with weight $1$. We need only adjust the weights of permutations $n\tau$ with a nonempty tail. Three left-to-right maxima in $\tau$ would form a $123$, so $\tau$ has one or two. A tail of length $m$ has just one exactly when it begins with $m$. Deleting this $m$ leaves an arbitrary member of $\mathcal A_{m-1}$, giving $C_{m-1}$ such tails. The remaining $C_m-C_{m-1}$ tails have two. Since $n\tau$ has length $m+1$, the respective length generating functions are
\[
 \sum_{m\geq1}C_{m-1}z^{m+1}=z^2C,\qquad
 \sum_{m\geq1}(C_m-C_{m-1})z^{m+1}=z(C-1)-z^2C.
\]
These two classes together have length generating function $z(C-1)$, so the permutations with zero occurrences contribute $C-z(C-1)$. Adding the contributions for zero, one, and two occurrences gives $\bigl(C-z(C-1)\bigr)+qz^2C+q^2\bigl(z(C-1)-z^2C\bigr)$ from which
\eqref{eq:local} follows.
\end{proof}

\section{The Wilf-classification}\label{sec:wilf}
Tannock and Ulfarsson~\cite[Sections 3.1 and 3.4]{TU} prove that, on $\Av(321)$, there are $29$ coincidence classes of decreasing mesh patterns of length two and $213$ of increasing ones. Complementation therefore gives $29$ increasing and $213$ decreasing coincidence classes on $\mathcal A$, for a total of $242$. We use these known \emph{coincidences}, not a previously known Wilf-classification on this host class.

Combining their coincidences with the equidistributions proved above leaves
$75$ blocks. Relative to the full class tables, precisely three pairs still
need to be joined:
\begin{equation}\label{eq:bridges}
 A_0\sim_W B_{34},\qquad
 B_{38}\sim_W B_{53},\qquad
 B_{114}\sim_W B_{181},
\end{equation}
where $A_0=\vcenter{\hbox{\mesh{0}{0}}}$,
$B_{34}=\vcenter{\hbox{\mesh{1}{34}}}$,
$B_{38}=\vcenter{\hbox{\mesh{1}{38}}}$,
$B_{53}=\vcenter{\hbox{\mesh{1}{53}}}$,
$B_{114}=\vcenter{\hbox{\mesh{1}{114}}}$, and
$B_{181}=\vcenter{\hbox{\mesh{1}{181}}}$. We establish all three directly.

\subsection{A single avoider of each length}
\begin{proposition}\label{prop:unique}
The avoidance series of $B_{34}=\vcenter{\hbox{\mesh{1}{34}}}$ on $\mathcal A$ is $(1-z)^{-1}$, the same as for $A_0=\vcenter{\hbox{\mesh{0}{0}}}$.
\end{proposition}
\begin{proof}
An initial descent is automatically a $B_{34}$ occurrence. Hence a nontrivial avoider begins with an ascent $a,n$. If $a<n-1$, the selected pair $n,n-1$ is a $B_{34}$ occurrence: the earlier entry $a$ is below $n-1$, and no intervening entry exceeds $n$. Thus an avoider must begin with $(n-1)n$.

Neither of these initial entries can participate in an occurrence with a later entry: the other initial entry blocks it in cell $(1,2)$ or $(0,1)$. For a pair wholly in the tail the initial entries do not affect the shading. Consequently the avoiders satisfy
\[
 \pi^{(0)}=\varepsilon,\quad\pi^{(1)}=1,\quad
 \pi^{(n)}=((n-1)n)\ominus\pi^{(n-2)}\quad(n\geq2).
\]
There is exactly one at each length. The pattern $A_0$ is avoided only by the decreasing permutation.
\end{proof}

\subsection{Two shifted Catalan classes}

\begin{proposition}\label{prop:shifted}
Both $B_{38}=\vcenter{\hbox{\mesh{1}{38}}}$ and
$B_{53}=\vcenter{\hbox{\mesh{1}{53}}}$ have avoidance series $1+z+z^2C$.
\end{proposition}

\begin{proof}
For $B_{38}$, an initial descent is an occurrence, so an avoider starts $a,n$. The pair $n,n-1$ forces $a=n-1$, as in the preceding proof. With this prefix all pairs in the tail are blocked by an earlier larger entry in the shaded cell $(0,2)$, and the initial two entries cannot participate in an occurrence. Thus, for $n\geq2$, the avoiders are exactly $(n-1)n\sigma$, where $\sigma\in\mathcal A_{n-2}$.

For $B_{53}$, an initial descent is again forbidden, so write the first two entries as $a,n$. When $n\geq3$, let $c$ be the third entry. If $c<a$, the pair $n,c$ is an occurrence. Hence $c>a$, and $123$-avoidance then forces $c=n-1$. Conversely, in a permutation $a,n,n-1,V$, the maximum blocks pairs starting at the first entry, the entry $n-1$ blocks later pairs starting at $n$, and an earlier maximum blocks pairs wholly in the tail. The pair $n,n-1$ itself is blocked by the earlier smaller entry $a$. These are all possible cases.

Deleting the entries $n,n-1$ in positions two and three gives any member $aV$ of $\mathcal A_{n-2}$; reinsertion preserves avoidance. At length two the unique avoider is $12$. Together with the empty permutation and singleton, the stated series follows.
\end{proof}

\subsection{The last comparison}
For a permutation in $\mathcal A$, define the events
\begin{align*}
 E&:\text{ the entry immediately preceding $1$ exists and is a left-to-right minimum};\\
 J&:\text{ the final entry is $b<n$, and the rightmost entry greater than $b$ is $b+1$}.
\end{align*}
Event $E$ is containment of $B_{123}=\vcenter{\hbox{\mesh{1}{123}}}$.
By Proposition~\ref{prop:indicators}, its generating function is
\[
                              T_{B_{123}}=\frac{z(C-1)}{1-z}.
\]
Event $J$ is containment of $B_{498}=\vcenter{\hbox{\mesh{1}{498}}}$,
the $rci$-image of $B_{123}$, and has the same series.

\begin{lemma}\label{lem:intersection}
The joint event $E\cap J$ has generating function $z^2+2zT_{B_{123}}$.
\end{lemma}
\begin{proof}
Use the unique form~\eqref{eq:Eform}, with $a$ the entry immediately preceding $1$, and let $\tau=\std(LaH)$. If $a\geq4$, the permutation ends in $32$, so $J$ is automatic. If $a=3$, $J$ holds precisely when $H$ is empty. If $a=2$ and $H$ is empty, the permutation ends in $21$ and $J$ is automatic. If $a=2$ and $H$ is nonempty, deleting $1$ and standardizing yields $\tau$, whose minimum is not the final entry. In this case, $\pi$ satisfies $J$ if and only if $\tau$ does.

The event $J$ on a permutation ending in $1$ means that the final two entries are $21$; its series is $z^2C$. For $a=2$, the condition $H\ne\varnothing$ means that the minimum of $\tau$ is not final. From $T_{B_{123}}$, which counts all $\tau$ satisfying $J$, we therefore subtract $z^2C$ for those ending in $21$. To recover $\pi$, we increase every entry of $\tau$ by one and insert $1$ immediately after $2$. This adds one entry, giving the contribution $z(T_{B_{123}}-z^2C)$. For $a\geq4$, $J$ is automatic, so the bijection in the proof of Proposition~\ref{prop:indicators} gives $\sum_{a\geq4}z^{a-1}(C-1)=z^3(C-1)/(1-z)$. We therefore obtain the exhaustive table
\begin{center}
\begin{tabular}{ll}\toprule
Case&Series for $E\cap J$\\\midrule
$a=2$, $H$ empty&$z^2C$\\
$a=2$, $H$ nonempty&$z(T_{B_{123}}-z^2C)$\\
$a=3$, $H$ empty&$z^3C$\\
$a=3$, $H$ nonempty&$0$\\
$a\geq4$&$z^3(C-1)/(1-z)$\\\bottomrule
\end{tabular}
\end{center}
Their sum simplifies to $z^2+2zT_{B_{123}}$.
\end{proof}

\begin{proposition}\label{prop:lastwilf}
Both $B_{114}=\vcenter{\hbox{\mesh{1}{114}}}$ and
$B_{181}=\vcenter{\hbox{\mesh{1}{181}}}$ have avoidance series
\begin{equation}\label{eq:lastwilf}
                (1-2z)C+2z+z^2
                =1+z+z^2+z^3C^4.
\end{equation}

For $n\geq3$ the common number is $C_n-2C_{n-1}$.
\end{proposition}
\begin{proof}
In an occurrence of $B_{114}$, let the selected entries be $a>b$. Every intervening entry is below $b$, no earlier entry is strictly between $b$ and $a$, and every later entry is above $b$. In particular, $b$ is a right-to-left minimum. If it is not final, then $b=1$: otherwise $1$ is earlier and, with $b$ and a later larger entry, forms $123$.

When $b=1$, the two selected entries must be adjacent and all entries before $a$ exceed $a$, so the occurrence is exactly event $E$. When $b$ is final, the rightmost entry greater than $b$ must be $a$, and the shading forces $a=b+1$; this is exactly event $J$. Conversely, each event supplies an occurrence. Hence containment is $E\cup J$. Inclusion-exclusion and Lemma~\ref{lem:intersection} give
\[
 F_{B_{114}}(z,0)=C-2T_{B_{123}}+(z^2+2zT_{B_{123}})=(1-2z)C+2z+z^2.
\]

For $B_{181}$, let an occurrence have entries $a>b$. All entries before $a$ lie strictly between $b$ and $a$; all intervening entries are below $b$; all entries after $b$ are below $b$ or above $a$.
If $a<n$, then $n$ is after $b$. An entry before $a$ would form $123$ with $a,n$, and an intervening entry would form $123$ with $b,n$. Thus the occurrence is the initial adjacent pair $a(a-1)$.
If $a=n$, the entries preceding it are exactly $(n-1)(n-2)\cdots(b+1)$ in decreasing order. Accordingly, for $n\geq3$, containment is the union of:
\begin{enumerate}
\item permutations starting with $n$;
\item permutations whose first two entries form a descending consecutive pair;
\item permutations starting with $(n-1)n$.
\end{enumerate}
Each listed condition also supplies an occurrence: choose $n-1$ as the lower partner in the first case and $n-2$ in the third. The three set sizes are $C_{n-1},C_{n-1},C_{n-2}$, respectively. The only intersection is the first two sets, of size $C_{n-2}$. Thus exactly $2C_{n-1}$ permutations contain the pattern. Lengths zero, one, and two each have one avoider. This proves the first expression in~\eqref{eq:lastwilf}; the second follows from $C=1+zC^2$.
\end{proof}

The two descriptions in the last proof also determine occurrence multiplicities. This gives explicit series for the two representatives in the final Wilf comparison.

\begin{corollary}\label{cor:lastdist}
With $V=2z(C-1)-z^2$, we have
\begin{align*}
 F_{B_{114}}(z,q)&=C+(q-1)V+q(q-1)z(1+z)T_{B_{123}},\\
 F_{B_{181}}(z,q)&=C+(q-1)V+q(q-1)z^2T_{B_{123}}.
\end{align*}
\end{corollary}
\begin{proof}
By Proposition~\ref{prop:lastwilf}, $V$ counts the permutations containing each pattern. For $B_{114}$, events $E$ and $J$ each supply a unique pair, and these pairs coincide exactly when the last two entries are $21$. That suffix has series $z^2C$, so the series for exactly two occurrences is $z^2+2zT_{B_{123}}-z^2C=z(1+z)T_{B_{123}}$.

For $B_{181}$, an occurrence whose upper entry is below $n$ is uniquely determined by the initial descending consecutive pair. If the upper entry is $n$ in position $k$, the preceding entries must be $(n-1)\cdots(n-k+1)$ and the lower partner must be $n-k$. Conversely, for this prefix followed by $n$, any nonempty $123$-avoiding tail on $[n-k]$ supplies that occurrence. Such a permutation also has the initial descending consecutive pair with upper entry below $n$ exactly when $k\geq3$. Hence the series for exactly two occurrences is $z^3(C-1)/(1-z)=z^2T_{B_{123}}$. In either case $C+(q-1)V$ has already assigned weight $q$ to each containing permutation, so the exactly-two series receives the correction $q^2-q$.
\end{proof}

\section{Completeness and finite separation}\label{sec:complete}
We explain precisely how the finite data in the appendices complete the proofs. This separates all-length equivalences from the finite computations needed only to disprove further equivalences.

\subsection{An exact enumeration rule}
For a permutation $\pi$, let $d(\pi)$ be the length of its initial decreasing prefix, with $d(\varepsilon)=0$. Define $\iota_k(\pi)$ by inserting a new maximum immediately after its first $k$ entries. Then
\begin{equation}\label{eq:generation}
 \mathcal A_0=\{\varepsilon\},\qquad
 \mathcal A_{n+1}=\{\iota_k(\pi):\pi\in\mathcal A_n,\ 0\leq k\leq d(\pi)\}.
\end{equation}
All children are distinct, including across different parents. Indeed, a newly inserted maximum completes a $123$ precisely when an increasing pair precedes it, and deletion of the maximum uniquely recovers its parent.

Here is a simultaneous exact counting formula for the $1024$ mesh statistics. For each selected pair of entries of type $\tau\in\{12,21\}$ in $\pi$, record the set $E\subseteq\{0,1,2\}^2$ of its empty cells. Let $h_{\tau,\pi}(E)$ be the number of pairs with that empty-cell set. Then
\begin{equation}\label{eq:subset}
  (\tau,R)(\pi)=\sum_{E\supseteq R}h_{\tau,\pi}(E),\qquad
  P_{n,(\tau,R)}(q)=\sum_{\pi\in\mathcal A_n}
       q^{\sum_{E\supseteq R}h_{\tau,\pi}(E)}.
\end{equation}
Equations~\eqref{eq:generation}--\eqref{eq:subset} use only integer operations and supply a uniform recursive computation for every distribution. In particular, they fully specify the finite certificates printed below without assuming any unproved equivalence.

\subsection{The distributional upper and lower bounds}
Consider the equivalence relation generated by $G$, Lemma~\ref{lem:forced}, all eight square images of the identities in Table~\ref{tab:universal} and Lemma~\ref{lem:separator}, and the comparisons in Propositions~\ref{prop:narayana}--\ref{prop:local}. All generators are proved equidistributions on $\mathcal A$. Taking their transitive closure gives precisely the $162$ rows of Table~\ref{tab:distribution}. This finite statement can be checked by applying the explicitly given cell maps and operations on encodings to the row entries. Within a row all entries are connected by the generators; none of the generators leaves its row.

For each representative $p$, the final column prints the integer vector
\begin{equation}\label{eq:distcert}
             v(p)=\bigl(P_{3,p}(3),P_{4,p}(3),P_{5,p}(3),P_{6,p}(3)\bigr).
\end{equation}
The $162$ vectors are pairwise distinct. Thus no two rows can be equidistributed, proving $D_{123}=162$. The upper bound uses all-length arguments; the lower bound uses exact enumeration of just $5,14,42,132$ host permutations at lengths three through six.

\subsection{The avoidance upper and lower bounds}
For completeness, the known $242$ coincidence classes can be identified without requiring a conversion of numbering conventions from~\cite{TU}. Compute the Boolean vector
\[
       \bigl(\ind_{p(\pi)>0}:\pi\in\bigcup_{n=0}^5\mathcal A_n\bigr)
\]
for each pattern. Exactly $242$ distinct vectors result. Actual coincidence refines this partition, and the known theorem gives exactly $242$ actual classes, so these finite Boolean classes are the actual coincidence classes. This cardinality argument uses the published coincidence theorem essentially; it does not infer an all-length coincidence merely from experimental agreement.

Joining these classes to the $162$ distribution classes gives $75$ blocks. The only further identifications in Table~\ref{tab:wilf} are exactly the three bridges~\eqref{eq:bridges}. Propositions~\ref{prop:unique}, \ref{prop:shifted}, and~\ref{prop:lastwilf} prove them. Consequently every row of Table~\ref{tab:wilf} is an all-length Wilf-class.

Its final column gives
\begin{equation}\label{eq:wilfcert}
             w(p)=\bigl(P_{3,p}(0),P_{4,p}(0),P_{5,p}(0),P_{6,p}(0),P_{7,p}(0)\bigr).
\end{equation}
These $72$ vectors are distinct, so no further merger is possible. This proves $W_{123}=72$ and completes Theorem~\ref{thm:main}.

\begin{remark}
Both separation bounds are sharp. The complete distribution polynomials for $A_{108}$ and $B_{239}$ agree through length five. At length six they are $116+16q$ and $114+18q$, respectively. The avoidance counts for $A_{42}$ and $B_{174}$ agree through length six and are $200$ and $202$ at length seven.  
\end{remark}

\subsection{Bounded occurrence multiplicities}\label{sec:bounded}

Put $M(p)=\sup_{\pi\in\mathcal A}p(\pi)$. This quantity is constant on each distribution class. A finite test suffices to decide whether $M(p)\geq r$. Indeed, retain the entries of any $r$ distinct occurrences and standardize. Deletion preserves $123$-avoidance and cannot put a point in a shaded cell of a retained occurrence. The $r$ occurrences remain distinct and use at most $2r$ entries.

\begin{theorem}\label{thm:bounded}
\begin{enumerate}
\renewcommand{\labelenumi}{\textup{(\roman{enumi})}}
\setlength{\itemsep}{2pt}
\item Every increasing mesh pattern either occurs at most once or admits arbitrarily many occurrences in $123$-avoiding permutations.
\item A decreasing pattern has bounded multiplicity exactly when at least two of the cells $(0,2)$, $(1,1)$ and $(2,0)$ are shaded.
\item Every length-two mesh pattern of bounded multiplicity on $\mathcal A$ occurs at most four times.
\item The numbers of distribution classes and patterns for each value of $M(p)$ are
\[
\begin{array}{lrrrrr}
\toprule
M(p)&1&2&3&4&\infty\\
\midrule
\text{Distribution classes}&22&40&2&9&89\\
\text{Patterns}&312&136&8&16&552\\
\bottomrule
\end{array}
\]
\end{enumerate}
\end{theorem}

\begin{proof}
(i) For an increasing pattern to occur twice, its shading must be contained in the intersection of the empty-cell sets of two increasing pairs in a host of length at most four. Taking the inclusion-maximal such intersections in~\eqref{eq:subset} gives the shadings $351,443,501$. They also suffice for arbitrarily many occurrences. For $A_{351}$ take every pair starting at $1$ in $1\,n(n-1)\cdots2$. For $A_{501}$ take every pair ending at $n$ in $(n-1)\cdots1\,n$. For $A_{443}$ take the copies of $12$ in their iterated skew sum. Removing shading preserves all these occurrences.

(ii) For a decreasing pair in $n(n-1)\cdots1$, only the three indicated cells can be occupied. If at most one is shaded, we can use all pairs starting at the first entry, all adjacent pairs, or all pairs ending at the last entry, according as the shaded cell is $(0,2)$, $(1,1)$, or $(2,0)$. If none is shaded, every pair works.

(iii) With at least two shaded, it suffices to bound $B_{68},B_{20},B_{80}$, since additional shading can only remove occurrences. For $B_{68}$ the upper entry is a left-to-right maximum and the lower a right-to-left minimum. Each kind of record forms an increasing subsequence, so there are at most two choices for each entry. For $B_{20}$ the upper entry is again a left-to-right maximum. Its possible lower partners increase from left to right, since otherwise the earlier partner would lie in cell $(1,1)$ of the later pair. Thus there are again at most four occurrences. Reverse-complementation gives the bound for $B_{80}$. All four pairs between the two blocks of $34\,12$ realize $B_{68}$.

(iv) For each bounded pattern we take the largest count in~\eqref{eq:subset} over hosts of length at most eight. The finite test above with $r\leq4$ makes these maxima exact. Grouping by the rows of Table~\ref{tab:distribution} gives the displayed counts.
\end{proof}

In particular, $312$ patterns occur at most once and $448$ at most twice. For the former, $F_p(z,q)=C+(q-1)T_p$. Table~\ref{tab:indicators} gives nine of the $22$ series $T_p$, Section~\ref{sec:oeis} gives one, and Section~\ref{app:indicators} gives the remaining twelve.

For ease of reference, the following are the indices of the $51$ classes with $2\leq M(p)\leq4$ in Table~\ref{tab:distribution}. Formula~\eqref{eq:bounded-series} also applies to decreasing indicators. 
\begin{center}\small
\begin{tabular}{@{}cl@{}}
\toprule
$M(p)$ & Distribution-class indices\\
\midrule
$2$ & 42, 44--46, 65--66, 70--72, 75--76, 79--81, 86--88, 92--93, 95--101, 103, 105,\\
    & 117, 120--121, 124, 128, 139--140, 148, 152, 155, 158--159\\
$3$ & 41, 64\\
$4$ & 39--40, 73--74, 77--78, 138, 151, 154\\
\bottomrule
\end{tabular}
\end{center}

\section{Occurrence distributions for patterns of bounded multiplicity}

\subsection{The remaining indicator distributions}\label{app:indicators}

Table~\ref{tab:more-indicators} completes the list of classes with $M(p)=1$. Write $R=1/(1-z)$ and $S=1/(1-2z)$. Since the selected pair is unique, each construction below counts the containing permutations directly.

\begingroup\small
\begin{longtable}{@{}rcl@{}}
\caption{Containing series for the remaining twelve indicator classes.}\label{tab:more-indicators}\\
\toprule
Class & Representative $p$ & $T_p$\\
\midrule\endfirsthead
\multicolumn{3}{c}{Table~\thetable\ (continued)}\\
\toprule
Class & Representative $p$ & $T_p$\\
\midrule\endhead
\bottomrule\endfoot
\D{15} & $A_{98}$ & $z^2CR^2$\\
\D{47} & $B_{31}$ & $C-R$\\
\D{82} & $B_{95}$ & $z^2R^3$\\
\D{94} & $B_{111}$ & $z(C-1)+z^3RS$\\
\D{104} & $B_{125}$ & $z^2S+z^3R^2$\\
\D{118} & $B_{183}$ & $2z(C-1)-z^2C$\\
\D{122} & $B_{229}$ & $C-R-z^3R/(1-3z+z^2)+z^3R^2$\\
\D{123} & $B_{231}$ & $z(C-1)+z^3R^2$\\
\D{125} & $B_{239}$ & $z^2C+z^3R^2$\\
\D{126} & $B_{245}$ & $z^2R^2+z^3R$\\
\D{127} & $B_{247}$ & $z^2R+z^3R$\\
\D{157} & $B_{365}$ & $C-1-z-z^2S$\\
\end{longtable}
\endgroup

Call the entries below, between and above the two selected values low, middle and high, respectively. A decreasing string on a prescribed interval contributes $R$ when its length is free.

\paragraph{The increasing pair.}
For $A_{98}=\vcenter{\hbox{\mesh{0}{98}}}$, denote the selected entries by $a<b$. The shading and Lemma~\ref{lem:forced} give the form $H\,a\,L\,b\,M$, where the letters denote the high (larger than $b$), low (less than $a$) and middle (between $a$ and $b$) entries. The high block is an arbitrary $123$-avoider. The low block decreases because it precedes $b$, and the middle block decreases because it follows $a$. These conditions suffice, giving $z^2CR^2$.

\paragraph{Conditions at the ends.}
Denote the decreasing pair by $a>b$. For $B_{31}=\vcenter{\hbox{\mesh{1}{31}}}$, $a$ is first and $b$ is the first subsequent entry below $a$. Only the empty permutation and those starting with $1$ are excluded, one at each length. 

For $B_{95}=\vcenter{\hbox{\mesh{1}{95}}}$ we also require $b=1$. The high entries decrease because they follow $a$, and the suffix after $1$ decreases. The three free lengths count the high entries before $1$, the high entries after $1$ and the middle entries.

For $B_{183}=\vcenter{\hbox{\mesh{1}{183}}}$, $a$ is first, $b=a-1$, and only low entries can intervene. If $a<n$, a low intervening entry would form $123$ with $b$ and $n$. Thus either $a=n$ or the permutation starts with a descending consecutive pair $a(a-1)$. Each condition contributes $z(C-1)$, by deleting $n$ or contracting the initial pair, and their intersection contributes $z^2C$.

For $B_{365}=\vcenter{\hbox{\mesh{1}{365}}}$ the selected entries are $n$ and $1$ in that order. In a nonempty avoider of length at least two with $1$ before $n$, these entries must be adjacent. The remaining values split freely between a decreasing prefix and a decreasing suffix, giving $z^2S$ permutations by length to subtract from $C-1-z$.

\paragraph{Splitting the middle values.}
For $B_{111}=\vcenter{\hbox{\mesh{1}{111}}}$ the permutation begins with $a$ and only middle entries may precede $b=1$ after $a$. If $a=n$, the tail is arbitrary. Otherwise a high entry follows $1$, so the middle entries before $1$ decrease, as does the whole suffix after $1$. Each middle value can go on either side of $1$, and the nonempty high block follows $1$ immediately. This gives $z(C-1)+z^3SR$.

For $B_{125}=\vcenter{\hbox{\mesh{1}{125}}}$ the pair $a1$ is adjacent and only middle entries may precede it. If $a=n$, the middle values split freely into decreasing strings on the two sides of $n1$. Otherwise a preceding middle entry would form $123$ with $a$ and $n$, so the pair is initial and the tail decreases. The two cases give $z^2S$ and $z^3R^2$.

\paragraph{A final block of high entries.}
For $B_{229}=\vcenter{\hbox{\mesh{1}{229}}},B_{231}=\vcenter{\hbox{\mesh{1}{231}}},B_{239}=\vcenter{\hbox{\mesh{1}{239}}},B_{245}=\vcenter{\hbox{\mesh{1}{245}}},B_{247}=\vcenter{\hbox{\mesh{1}{247}}}$, the entries after $b$ are precisely the high entries. If this block is nonempty, it decreases and forces the entire prefix ending at $b$ to decrease. Hence $a$ is first and $b=1$. The intervening middle string has arbitrary length for the first three patterns and is empty for the last two (forcing $a=2$). The contributions are therefore $z^3R^2$ and $z^3R$, respectively.

It remains to take $a=n$ and $b$ final. For $B_{231}$ the first entry is $n$ and the remaining nonempty permutation is arbitrary. For $B_{239}$ we also require $b=1$, leaving an arbitrary interior. For $B_{245}$ the middle entries precede $n$ and the low entries lie between $n$ and $b$. Both strings decrease, giving $z^2R^2$. For $B_{247}$ the middle string is empty, so $b=n-1$ and the contribution is $z^2R$.

For $B_{229}$ start with all permutations in which $n$ is not final, counted by $C-R$ since a permutation ending in $n$ has decreasing prefix. We must exclude those with a low entry before $n$. Let $i,j$ count the middle entries before and after $n$, and let $\ell\geq1,k\geq0$ count the low entries before and after $n$. The prefix before $n$ decreases, all low entries decrease because they precede $b$, and the middle entries after $n$ decrease because a low entry precedes them. Choose the $i$ earlier middle values and interleave the $j$ later ones with the $k$ remaining low values. Every choice works. 
For fixed $j$, the sums over $i$ and $k$ are independent. 
By the binomial series, each equals
$\sum_{r\geq0}\binom{j+r}{r}z^r=(1-z)^{-j-1}=R^{j+1}.$
Since $\ell\geq1$, the sum over $\ell$ contributes $\sum_{\ell\geq1}z^\ell=zR$. Thus the excluded series is
\[
\begin{aligned}
 z^2\sum_{\substack{i,j,k\geq0\\\ell\geq1}}
 \binom{i+j}{i}\binom{j+k}{k}z^{i+j+k+\ell}
 &=z^2\sum_{j\geq0}z^j(zR)\bigl(R^{j+1}\bigr)^2\\
 &=z^3R\sum_{j\geq0}z^jR^{2j+2}
 =\frac{z^3}{(1-z)(1-3z+z^2)}.
\end{aligned}
\]

\subsection{Occurrence series for bounded decreasing patterns}\label{app:bounded}

We give a single generating function for all $256$ decreasing patterns of bounded multiplicity (see Theorem~\ref{thm:bounded}(ii)). Its summands involve at most $13$ distinguished positions, independently of the length of the permutation. The key is to locate every possible endpoint of an occurrence before counting the ways to fill the gaps.

\paragraph{Two orders on the entries.}
Let $L_1,\ldots,L_r$ be the left-to-right minima and $U_1,\ldots,U_m$ the other entries, each listed from left to right. Both lists decrease. Write a word $P$ in the letters $L,U$ by reading the permutation from left to right, and a word $V$ by reading the entries in decreasing order of value. In both words, the $i$th occurrence of $L$ represents $L_i$ ($1\leq i\leq r$), and the $j$th occurrence of $U$ represents $U_j$ ($1\leq j\leq m$). Put $n=r+m$. For $X\in\{P,V\}$ and $0\leq t\leq n$, let $u_X(t)$ denote the number of occurrences of $U$ in the first $t$ positions of $X$. For example, if $\pi=42513$, then $(L_1,L_2,L_3)=(4,2,1)$ and $(U_1,U_2)=(5,3)$. Thus $P=LLULU$ and $V=ULULL$. The first $U$ in both words represents $5$, and we have $u_P(3)=1$ and $u_V(3)=2$.

These word pairs are characterized by equal letter totals and
\begin{equation}\label{eq:wordgap}
 u_P(t)\leq u_V(t-1)\qquad(1\leq t\leq n).
\end{equation}
Indeed, $U_j$ must occur strictly later in $P$ than in $V$, since it has an earlier smaller entry. Equivalently, more $L$'s precede it in $P$ than in $V$. Conversely, assigning values in the order $V$ makes each $U_j$ a non-minimum and each $L_i$ a minimum, since every $U_j$ preceding $L_i$ in $P$ also precedes it in $V$. The two decreasing lists preclude a $123$.

\paragraph{Choosing the endpoints.}
By Theorem~\ref{thm:bounded}, after reverse-complementation if necessary, the shading contains that of $B_{20}=\vcenter{\hbox{\mesh{1}{20}}}$ or $B_{68}=\vcenter{\hbox{\mesh{1}{68}}}$. Denote the resulting shading by $s$. In both cases the upper entry $a$ is a left-to-right maximum, hence $a=L_1$ or $a=U_1$. 
 For $B_{68}$ the lower entry is a right-to-left minimum, hence $b=L_r$ or $b=U_m$. 
For $B_{20}$, we consider two cases. If $a=L_1$, then $a$ is the first entry of the permutation, so every $U$ lies to its right. The only candidates for $b$ are therefore $L_2$ and the first $U$ smaller than $L_1$, that is, the first $U$ after $L_1$ in $V$. If $a=U_1$, then every $L$ to its right is smaller than $U_1$ because it is a left-to-right minimum. The only candidates for $b$ are therefore $U_2$ and the first $L$ after $U_1$ in $P$. In either case, choosing a later entry from the same list would place the corresponding candidate between $a$ and $b$ in both position and value, in the shaded cell $(1,1)$.

Thus we mark the first two and the last members of each list, together with the first $U$ after $L_1$ in $V$ and the first $L$ after $U_1$ in $P$. Ignore nonexistent entries and mark each entry only once. We mark the same entries in both words.

\paragraph{Counting the gaps.}
Read the words in parallel. A column is {\em distinguished} if either letter denotes a marked entry. Between distinguished columns, including the initial and final gaps, retain just the length $d$ and the numbers $i,j$ of $U$'s in $P,V$, respectively. If $h$ is the excess of $U$'s in $V$ over those in $P$ before the gap, put
\begin{equation}\label{eq:gapdet}
 K_h(d,i,j)=
 \binom di\binom dj-\binom{d+1}{h+1+j}\binom{d-1}{i-h-1}
 \qquad(d\geq1,\ h+j\geq i).
\end{equation}
We take $K_h(0,0,0)=1$, and use zero for infeasible parameters and out-of-range binomial coefficients.

To see this, draw paths with steps $(1,0)$ and $(1,1)$ for $L$ and $U$, respectively. The $P$-path goes from $(0,0)$ to $(d,i)$ and the $V$-path from $(1,h+1)$ to $(d+1,h+1+j)$. At abscissa $t$ the lower path has taken $t$ steps and the upper one $t-1$, so~\eqref{eq:wordgap} is exactly the condition that the lower path stay strictly below the upper one. Of the $\binom di\binom dj$ pairs, those that meet are counted by exchanging tails at the first common vertex. Every pair with exchanged endpoints meets, since their vertical order reverses weakly over the common abscissae. This gives the second product in~\eqref{eq:gapdet}.

For example, consider the $123$-avoiding permutation $\pi=(10)9(12)(11)75386412$. Its two lists are $(L_1,\ldots,L_6)=(10,9,7,5,3,1)$ and $(U_1,\ldots,U_6)=(12,11,8,6,4,2)$. We first mark $L_1,L_2,L_6$ and $U_1,U_2,U_6$. In $V$, the first $U$ after $L_1=10$ is $U_3=8$, since $12$ and $11$ precede $10$ in decreasing order of value. In $P$, the first $L$ after $U_1=12$ is $L_3=7$. We therefore also mark $U_3$ and $L_3$ in both words. With marked entries in bold and the nonempty gaps boxed, we obtain
\[
\begin{aligned}
 P&=\mathbf{LLUUL}L\,\boxed{L}\,\mathbf{U}\,\boxed{UU}\,\mathbf{LU},\\
 V&=\mathbf{UULLUL}\,\boxed{U}\,L\,\boxed{UL}\,\mathbf{UL}.
\end{aligned}
\]
Before the first gap, $P$ and $V$ contain two and three $U$'s, respectively, so $h=1$. The gap consists of $L$ in $P$ and $U$ in $V$, giving $(d,i,j)=(1,0,1)$ and $K_1(1,0,1)=1$. Before the second gap, the corresponding counts are three and four, so again $h=1$. Here $(d,i,j)=(2,2,1)$, and~\eqref{eq:gapdet} gives
\[
 K_1(2,2,1)=\binom22\binom21-\binom33\binom10=2-1=1.
\]
Indeed, $P$ must contain $UU$ in this gap, while $V$ can initially be filled with either $UL$ or $LU$. Choosing $LU$ would give $u_P(10)=5>4=u_V(9)$, violating~\eqref{eq:wordgap}. In the path description, the lower path takes two diagonal steps from $(0,0)$ to $(2,2)$, while the upper path starts at $(1,2)$. An initial $L$ takes the upper path to $(2,2)$, where the paths meet. An initial $U$ takes it to $(2,3)$, keeping the paths disjoint. Thus only $UL$ is admissible, and the two gaps together contribute $1$.

\paragraph{The generating function.}
A record $\rho$ consists of the two letters in each distinguished column and the triples $(d,i,j)$ for the gaps. The following rules specify the summation set $\mathcal R$ directly.
\begin{itemize}
\item Choose $r,m\geq0$ and at most $13$ distinguished columns (each word contains at most eight marked entries but the first two columns and the last column contain marked entries in both words). Choose the letters and nonnegative gap data with $i,j\leq d$ giving the prescribed letter totals in both words. Require~\eqref{eq:wordgap} at each distinguished column and a positive factor $K_h$ in each gap.
\item Require the first two and last ranks of each list to appear in distinguished columns in both words. Compute the two additional marked ranks from the prefix counts at the first $L$ in $V$ and the first $U$ in $P$. Require every marked rank in each word to occur in a distinguished column and every distinguished column to contain at least one mark. These tests use only prefix counts, since the ranks of each letter in a gap form a consecutive interval.
\end{itemize}
We also include the empty record, corresponding to the empty permutation.

To count occurrences of a pattern $B_s$ from a record $\rho$, consider two marked entries $a$ and $b$ such that $a$ precedes $b$ in both words. In $P$ this means that $a$ lies to the left of $b$ in the permutation, and in $V$ it means that $a>b$. Thus $(a,b)$ is a decreasing pair. It remains to check whether every shaded cell is empty.

Write $\alpha$ and $\beta$ for the indexed letters representing $a$ and $b$, respectively, and split the words as follows.
\[
 P=P_0\,\alpha\,P_1\,\beta\,P_2,\qquad
 V=V_0\,\alpha\,V_1\,\beta\,V_2.
\]
The three parts $P_0,P_1,P_2$ represent the entries to the left of $a$, between $a$ and $b$, and to the right of $b$, respectively. They correspond to the three columns of the mesh from left to right. The parts $V_0,V_1,V_2$ represent the entries larger than $a$, strictly between $a$ and $b$ in value, and smaller than $b$, respectively. They correspond to the three rows from top to bottom. Since the rows are numbered from bottom to top, cell $(x,y)$ contains exactly the entries represented in both $P_x$ and $V_{2-y}$.

To identify these entries, consider each letter $X\in\{L,U\}$ separately. For $k=0,1,2$, put
\[
 I_k^X=\{i:X_i\text{ occurs in }P_k\},\qquad
 J_k^X=\{i:X_i\text{ occurs in }V_k\}.
\]

An index $i$ belongs to $I_x^X\cap J_{2-y}^X$ precisely when the entry $X_i$ lies in cell $(x,y)$. Thus the cell is empty if and only if
\[
 I_x^L\cap J_{2-y}^L=\varnothing
 \qquad\text{and}\qquad
 I_x^U\cap J_{2-y}^U=\varnothing.
\]
For example, take $(a,b)=(12,7)=(U_1,L_3)$ in the permutation of length $12$ above. With the indices shown, the middle parts are $P_1=U_2$ and $V_1=U_2L_1L_2U_3$. Hence $I_1^U\cap J_1^U=\{2\}\cap\{2,3\}=\{2\}$. The central cell contains $U_2=11$, so the pair is not an occurrence of $B_{20}$, whose central cell is shaded.

Let $e_s(\rho)$ be the number of decreasing pairs of marked entries for which every shaded cell of $B_s$ is empty. For every bounded decreasing pattern $p$ we obtain
\begin{equation}\label{eq:bounded-series}
 \displaystyle F_p(z,q)=
 \sum_{\rho\in\mathcal R} z^{r+m}q^{e_s(\rho)}
 \prod_{\text{gaps of }\rho} K_h(d,i,j).
\end{equation}
Indeed, all fillings of a record have the same marked ranks and pass exactly the same cell tests. Every occurrence has both endpoints marked, and the fillings of successive gaps are independent once their totals are fixed. Conversely, each word pair gives a unique record. This proves the formula, including the constant term. For a fixed coefficient of $z^n$ all summation indices are bounded by $n$ and their number is bounded independently of $n$.

\paragraph{A closed form for $\mathrm D_{73}$.}
For the only pattern $B_{68}=\vcenter{\hbox{\mesh{1}{68}}}$ in $\mathrm D_{73}$, we can evaluate the distribution directly. For $n\geq3$ let $x=\pi_1$ and $y=\pi_n$. An occurrence joins a left-to-right maximum to a later, smaller right-to-left minimum. The possible maxima are $x,n$ and the possible minima are $1,y$. If $x=n$ and $y=1$ there is one occurrence, and if exactly one equality holds there are two. These cases account for $C_{n-2}$ and $2(C_{n-1}-C_{n-2})$ permutations, respectively.

In the remaining case, $x\ne n$ and $y\ne1$. By inclusion--exclusion, there are $C_n-2C_{n-1}+C_{n-2}$ such permutations. We start with four candidate pairs $(x,1)$, $(n,y)$, $(x,y)$ and $(n,1)$. The first two fail only when $x=1$ and $y=n$, respectively. To count the failures of the other two pairs, consider the following cases.
\begin{itemize}
\item The pair $(x,y)$ fails, that is, $x<y$. We must have $y=x+1$, since any entry strictly between $x$ and $y$ in value would complete a $123$ with them. The interior is an arbitrary shuffle of the decreasing strings $n\cdots(y+1)$ and $(x-1)\cdots1$. Indeed, an ascent among the high entries would form a $123$ with $x$, and an ascent among the low entries would form one with $y$. Conversely, each shuffle gives a union of two decreasing subsequences. Choosing the positions of the $x-1$ low entries gives
\[
 \sum_{x=1}^{n-1}\binom{n-2}{x-1}=2^{n-2}
\]
permutations.

\item The pair $(n,1)$ fails, that is, $1$ precedes $n$. Any entry between them would form a $123$ with them, so $1$ and $n$ are adjacent. The prefix before $1$ and the suffix after $n$ must both decrease. Each of the other $n-2$ entries can be assigned freely to either part, giving $2^{n-2}$ permutations.
\end{itemize}

The intersection of these cases contains only one permutation  $x(x-1)\cdots1\,n(n-1)\cdots(x+1)$ for  each $x\in [n-1]$,  because the low entries in the shuffle must all precede the high entries.  The two exceptional cases $x=1$ and $y=n$ both lie in this intersection. In the former, $(x,1)$ is lost as well, and in the latter, $(n,y)$ is lost as well.

Write
\[
 F_{B_{68}}(z,q)=1+z+(1+q)z^2+\sum_{i=1}^4 q^i H_i(z),
\]
where $H_i$ counts permutations of length at least three with exactly $i$ occurrences. Using the notation
\[
\begin{aligned}
 A&=\sum_{n\geq3}C_{n-2}z^n=z^2(C-1),&
 X&=\sum_{n\geq3}z^n=\frac{z^3}{1-z},\\
 B&=\sum_{n\geq3}C_{n-1}z^n=z(C-1-z),&
 Y&=\sum_{n\geq3}2^{n-1}z^n=\frac{4z^3}{1-2z},\\
 D&=\sum_{n\geq3}C_nz^n=C-1-z-2z^2,&
 Z&=\sum_{n\geq3}(n-1)z^n=\frac{z^3(2-z)}{(1-z)^2},\\
\end{aligned}
\]
from the discussion above we have
\[
\begin{aligned} 
 H_1&=A+2X,& H_2&=2(B-A)+Z-2X,\\
 H_3&=Y-2Z,& H_4&=D-2B+A-Y+Z.
\end{aligned}
\]

\section{Refinements and connections with the OEIS}\label{sec:refinements}

\subsection{Joint distributions with descents and the number of skew components}\label{sec:joint-descents}
A \emph{descent} of $\pi=\pi_1\cdots\pi_n$ is an index $i$ with $1\leq i<n$ and $\pi_i>\pi_{i+1}$. We write $\operatorname{des}(\pi)$ for the number of such indices. The three shaded cells in the middle column of $B_{56}=\vcenter{\hbox{\mesh{1}{56}}}$ force the two selected entries to be adjacent, so $B_{56}(\pi)=\operatorname{des}(\pi)$ on all permutations. We retain the standard notation $\operatorname{des}$ for this statistic.

The \emph{skew components} of a nonempty permutation are the standardized blocks obtained by cutting at every proper skew cut. Each component is \emph{skew-indecomposable}, meaning that it has no proper skew cut. We write $\kappa(\pi)$ for the number of components and set $\kappa(\varepsilon)=0$.

By Proposition~\ref{prop:ballot}, the occurrence count of $B_{283}=\vcenter{\hbox{\mesh{1}{283}}}$ is $\kappa-1$ on nonempty permutations. This decomposition also gives a joint classification for the increasing patterns. An increasing pair lies in one component, and the other components can affect only two cells of its mesh. For a mesh pattern $p$, write
\[
 H_p(z,q,u,t)=\sum_{\pi\in\mathcal A}z^{|\pi|}q^{p(\pi)}
   u^{\kappa(\pi)}t^{\operatorname{des}(\pi)}.
\]
Set $F_{p,t}:=F_{p,t}(z,q)=H_p(z,q,1,t)$ and $C_t:=H_p(z,1,1,t)$. We use the same substitution convention for $C_t(x)$ as for $C(x)$, keeping $t$ fixed. For an increasing pattern $p=(12,R)$, put $s(p)=|R\cap\{(0,2),(2,0)\}|$.

An explicit finite coefficient formula for every increasing $F_{p,t}$ is given in Section~\ref{app:descent-series}. The following closed form evaluates the common unmarked series:
\begin{equation}\label{eq:descent-catalan}
 C_t=1+\frac{C\!\left(zt(1+(1-t)z)\right)-1}{t}
 =1+\frac1t\left(\frac{2}{1+\sqrt{1-4zt(1+(1-t)z)}}-1\right).
\end{equation}
The quotient by $t$ is interpreted by its polynomial coefficients. In particular, $C_t$ specializes to $1+z+z^2$ at $t=0$. The descent polynomial on $\mathcal A_n$ is precisely $P_{n,B_{56}}(q)$, and Barnabei, Bonetti and Silimbani~\cite[Theorem~6]{BBS} obtained its generating function $C_t=F_{B_{56}}(z,t)$. A derivation is included below. Here we refine these polynomials by recording, jointly with descents, the number of occurrences of any increasing mesh pattern of length two and the number of skew components.

\begin{proposition}\label{prop:skewjoint}
For $s=s(p)$, the joint generating function is
\[
 H_p(z,q,u,t)=
 \begin{cases}
 \displaystyle 1+\frac{u(F_{p,t}-1)}{1+(1-u)t(F_{p,t}-1)}, &s=0,\\[8pt]
 \displaystyle 1+\frac{u(F_{p,t}-1)}{1+(1-u)t(C_t-1)}, &s=1,\\[8pt]
 \displaystyle 1+\frac{u(C_t-1)}{1+(1-u)t(C_t-1)}+u(F_{p,t}-C_t), &s=2 .
 \end{cases}
\]
Two increasing mesh patterns are jointly equidistributed with $\kappa$ and
$\operatorname{des}$ if and only if they have the same $F_{p,t}$ and the same
value of $s$. At $t=1$, two increasing mesh patterns are jointly
equidistributed with $\kappa$ if and only if they are equidistributed and
have the same value of $s$. There are exactly $23$ joint classes at $t=1$,
obtained from the $22$ distribution classes of increasing patterns by
splitting the increasing part of $\mathrm D_4$.
\end{proposition}
\begin{proof}
Let $K_p$ be the occurrence and descent series for one nonempty
skew-indecomposable component, and let $D_t$ be its specialization at $q=1$.
Each cut between consecutive components contributes one descent. For an
increasing pair in a component, all entries in earlier components occupy
cell $(0,2)$, and all entries in later components occupy cell $(2,0)$.
When $s=0$, occurrences add over all components, giving
$H_p=1+uK_p/(1-utK_p)$. When $s=1$, occurrences are confined to the first
or last component, according to the shaded cell, giving
$H_p=1+uK_p/(1-utD_t)$. When $s=2$, any permutation with at least two
components avoids $p$, giving $H_p=1+uD_t/(1-utD_t)+u(K_p-D_t)$.
Setting $u=1$ gives $F_{p,t}$ in each case, and
$C_t=1+D_t/(1-tD_t)$. Eliminating $K_p$ and $D_t$ gives the stated formula.

Thus $F_{p,t}$ and $s$ determine the joint series. Conversely, setting
$u=1$ recovers $F_{p,t}$, and the coefficient of $z^3qu^2t$ is $2-s$.
Indeed, only $12\ominus1$ and $1\ominus12$ have two components at length
three. Each has one descent and one increasing pair, with an outside
entry in one of the two cells under consideration. Setting $t=1$ gives
the corresponding criterion with $\kappa$ alone.

The value of $s$ is constant on each reduced orbit in Table~\ref{tab:distribution}. Among the increasing encodings, only $\mathrm D_4$ has two values of $s$, represented by $A_6=\vcenter{\hbox{\mesh{0}{6}}}$ and $A_{10}=\vcenter{\hbox{\mesh{0}{10}}}$ with $s=1$ and $s=0$, respectively. This gives $23$ classes.
\end{proof}

\subsection{An explicit coefficient formula for the descent refinements}\label{app:descent-series}
The following uniform formula evaluates every $F_{p,t}$ needed in Proposition~\ref{prop:skewjoint}; no separate list of the increasing classes is required. For $r\geq1$ and $m\geq0$, let $\Omega_{r,m}$ consist of pairs of weakly increasing integer sequences $a=(a_1,\ldots,a_m)$ and $b=(b_1,\ldots,b_m)$ satisfying
\[
 1\leq a_1\leq\cdots\leq a_m\leq r,\qquad
 0\leq b_1\leq\cdots\leq b_m<r,\qquad b_j<a_j.
\]
For $m=0$, this set contains the pair of empty sequences. Put $d(a)=|\{a_1,\ldots,a_m\}|$, with $d(\varnothing)=0$.

For $b_j<i\leq a_j$, define $E_R(i,j)$ to be $1$ if every shaded off-diagonal cell satisfies its test in the following table, and $0$ otherwise. Diagonal cells require no test, by Lemma~\ref{lem:forced}.
\begin{center}\small
\begin{tabular}{@{}cl@{\qquad}cl@{}}
\toprule
Cell & Empty if and only if & Cell & Empty if and only if\\\midrule
$(0,1)$ & $i=b_j+1$ & $(1,2)$ & $j=1$ or $a_{j-1}<i$\\
$(0,2)$ & $b_j=0$ and $i\leq a_1$ & $(2,0)$ & $a_j=r$ and $b_m<i$\\
$(1,0)$ & $i=a_j$ & $(2,1)$ & $j=m$ or $i\leq b_{j+1}$\\
\bottomrule
\end{tabular}
\end{center}
Set $M_R(a,b)=\sum_{j=1}^m\sum_{i=b_j+1}^{a_j}E_R(i,j)$, which is $0$ for $m=0$.
For every increasing mesh pattern $p=(12,R)$, the desired explicit finite formula is
\begin{equation}\label{eq:uniform-descent}
 [z^n]F_{p,t}(z,q)
 =\sum_{r=1}^n\ \sum_{(a,b)\in\Omega_{r,n-r}}
        t^{\,n-1-d(a)}q^{M_R(a,b)}\quad(n\geq1),
 \qquad [z^0]F_{p,t}=1.
\end{equation}
Thus every coefficient is a finite sum over explicitly bounded integers, with only six elementary shading tests.

\begin{proof}
Write the left-to-right minima of a nonempty $123$-avoider as $L_1>\cdots>L_r$ and its other entries as $U_1>\cdots>U_m$, both in position order. Define $a_j$ to be the number of minima preceding $U_j$, and $b_j$ the number of minima greater than $U_j$. These are weakly increasing sequences satisfying the displayed bounds. The inequality $b_j<a_j$ says precisely that $U_j$ has a smaller predecessor. Conversely, $a$ specifies the position order of the two decreasing strings and $b$ their value order. Their interleaving avoids $123$, and the inequalities ensure that the designated $L_i$ are exactly its minima. Hence this is a bijection with $\Omega_{r,m}$.

Every increasing pair is uniquely $(L_i,U_j)$ with $b_j<i\leq a_j$. Comparing the other minima and non-minima with its two entries gives the six emptiness tests in the table, so its occurrence count is $M_R(a,b)$. Finally, each distinct value of $a_j$ specifies one nonempty word $w_i$ in~\eqref{eq:dyck}, and hence one ascent. There are $d(a)$ ascents and $n-1-d(a)$ descents. Substitution gives~\eqref{eq:uniform-descent}.
\end{proof}

\subsection{A descent-refined Narayana series}\label{sec:descent-narayana}
The pattern $A_2=\vcenter{\hbox{\mesh{0}{2}}}$, which counts non-left-to-right minima, provides a natural closed-form illustration of Proposition~\ref{prop:skewjoint}. Write $\Theta(z,q,t)=1+t(F_{A_2,t}(z,q)-1)$ and put $a=1+(q-1)zt$ and $b=qzt(1+(1-t)z)$. Then
\begin{equation}\label{eq:descent-narayana}
 F_{A_2,t}(z,q)=1+\frac{\Theta-1}{t},
 \qquad \Theta=\frac{2}{a+\sqrt{a^2-4b}}.
\end{equation}
At $t=1$ this is $N(z,q)$ in Proposition~\ref{prop:narayana}, and at $q=1$ it gives~\eqref{eq:descent-catalan}. Since $s(A_2)=0$, substitution into Proposition~\ref{prop:skewjoint} also gives an explicit series for $(A_2,\kappa,\operatorname{des})$.

\begin{proof}[Derivation of~\eqref{eq:descent-narayana}]
In the decomposition $\pi=m_1w_1\cdots m_rw_r$ used in~\eqref{eq:dyck}, a nonempty $w_j$ contributes one ascent. If the corresponding Dyck path has down-run lengths $d_1,\ldots,d_r$, then
\[
 A_2(\pi)=\sum_{j=1}^r(d_j-1),\qquad
 \operatorname{des}(\pi)=r-1+\sum_{j=1}^r\max(d_j-2,0).
\]
Thus $\Theta$ weights every down-run of length $d\geq1$ by $q^{d-1}t^{1+\max(d-2,0)}$. Reflect the path and encode a plane tree by replacing each vertex of outdegree $d$, in preorder, with $U^dD$, deleting the final $D$. The positive outdegrees are exactly the original down-run lengths. Root decomposition therefore gives
\[
 \Theta=1+zt\Theta+\frac{qtz^2\Theta^2}{1-qtz\Theta},
 \qquad b\Theta^2-a\Theta+1=0.
\]
Solving for the root with constant term $1$ proves the formula.
\end{proof}

\subsection{A joint contraction identity and big descents}\label{sec:big-descents}
The comparison in Proposition~\ref{prop:bonds} admits a joint refinement. The pattern $B_{59}=\vcenter{\hbox{\mesh{1}{59}}}$ counts adjacent left-to-right minima, while $B_{186}=\vcenter{\hbox{\mesh{1}{186}}}$ counts \emph{small descents}, that is, adjacent pairs $a(a-1)$. Along with $\operatorname{des}=B_{56}$, we record the pattern $A_{104}=\vcenter{\hbox{\mesh{0}{104}}}$. On $\mathcal A$, the shaded cells and the forced-empty diagonal cells leave no intervening entry and no entry below the lower selected entry. Thus the only possible occurrence is the adjacent ascent from $1$ to its successor, and
\[
 A_{104}(\pi)=
 \begin{cases}
 1-\delta_{\pi_{|\pi|},1},&\pi\ne\varepsilon,\\
 0,&\pi=\varepsilon,
 \end{cases}
\]
where $\delta$ is the Kronecker delta.

\begin{proposition}\label{prop:joint-contraction}
The triples $(B_{59},\operatorname{des},A_{104})$ and $(B_{186},\operatorname{des},A_{104})$ are jointly equidistributed on $\mathcal A$. More explicitly, for $j\in\{59,186\}$ and $x=z/(1-(q-1)zt)$,
\begin{equation}\label{eq:joint-contraction}
 \begin{aligned}
 \sum_{\pi\in\mathcal A}z^{|\pi|}q^{B_j(\pi)}t^{\operatorname{des}(\pi)}v^{A_{104}(\pi)}
 &=1+(1-v)x+\bigl(v+(1-v)tx\bigr)\bigl(C_t(x)-1\bigr).
 \end{aligned}
\end{equation}
Here $C_t(x)$ denotes $C_t$ with $z$ replaced by $x$. In particular,
\begin{equation}\label{eq:descent-bonds}
                 F_{B_{59},t}(z,q)=F_{B_{186},t}(z,q)=C_t\!\left(\frac{z}{1-(q-1)zt}\right).
\end{equation}
\end{proposition}
\begin{proof}
Both contractions in Proposition~\ref{prop:bonds} remove exactly one descent per marked pair and preserve $A_{104}$. For adjacent minima the deleted upper entries are neither $1$ nor the final entry. Contracting a decreasing bond also preserves whether the final entry is the minimum. The same inverse constructions therefore give, for $n\geq1$ and $0\leq k<n$,
\[
 \sum_{\pi\in\mathcal A_n}\binom{B_j(\pi)}k t^{\operatorname{des}(\pi)}v^{A_{104}(\pi)}
 =\binom{n-1}k t^k
    \sum_{\tau\in\mathcal A_{n-k}}t^{\operatorname{des}(\tau)}v^{A_{104}(\tau)}.
\]
Expanding in powers of $q-1$ replaces $z$ by $x$ in the unmarked series. Nonempty permutations ending in $1$ have series $z(1+t(C_t-1))$, since deleting their final $1$ removes one descent unless the permutation is a singleton. Weighting the remaining nonempty permutations by $v$ gives~\eqref{eq:joint-contraction}.
\end{proof}

No square symmetry can interchange $B_{59}$ and $B_{186}$, since they have one and zero shaded corners, respectively.

A \emph{big descent} is an adjacent pair $a b$ with $a>b+1$. Write $\operatorname{bdes}(\pi)$ for its count and put $\operatorname{rbdes}(\pi)=\operatorname{bdes}(\pi)+A_{104}(\pi)$, the number of right big descents in the terminology of Elizalde et al.~\cite{ERZ}. The pattern $A_2$ gives the following joint distribution.
\begin{corollary}\label{cor:big-descents}
The triples $(\operatorname{rbdes},\operatorname{des},A_{104})$ and $(A_2,\operatorname{des},A_{104})$ are jointly equidistributed on $\mathcal A$. In particular,
\[
 \sum_{\pi\in\mathcal A}z^{|\pi|}q^{\operatorname{rbdes}(\pi)}t^{\operatorname{des}(\pi)}
                       =F_{A_2,t}(z,q).
\]
If $\mathcal B(z,q,t)=\sum_{\pi\in\mathcal A}z^{|\pi|}q^{\operatorname{bdes}(\pi)}t^{\operatorname{des}(\pi)}$, then
\begin{equation}\label{eq:big-descent-series}
 q(\mathcal B-1)
   =\bigl(1+(q-1)zt\bigr)(F_{A_2,t}-1)+(q-1)z.
\end{equation}
At $t=1$ these recover the distributions
\[
 \#\{\pi\in\mathcal A_n:\operatorname{rbdes}(\pi)=k\}
       =\frac1n\binom nk\binom n{k+1}\quad(n\geq1,\ 0\leq k<n),
\]
\[
 \#\{\pi\in\mathcal A_n:\operatorname{bdes}(\pi)=k\}
       =\frac{2}{n+1}\binom{n+1}{k+2}\binom{n-2}k\quad(n\geq2,\ 0\leq k\leq n-2).
\]
\end{corollary}
\begin{proof}
For nonempty $\pi=m_1w_1\cdots m_rw_r$, let $\ell$ be the number of nonempty words $w_j$. Then
\[
 \operatorname{des}=|\pi|-1-\ell,\qquad
 B_{59}=r-1-\ell+A_{104},\qquad
 \operatorname{des}-B_{59}+A_{104}=|\pi|-r=A_2.
\]
Since $\operatorname{bdes}=\operatorname{des}-B_{186}$, Proposition~\ref{prop:joint-contraction} gives the joint equality. Consequently, $\mathcal B$ also counts $A_2-A_{104}$. The nonempty permutations ending in $1$ contribute $z(1+t(F_{A_2,t}-1))$, because appending a minimum leaves $A_2$ unchanged. Weighting the remaining permutations by an additional $q^{-1}$ gives~\eqref{eq:big-descent-series}. Setting $t=1$ and extracting coefficients from $N(z,q)$ gives the stated formulas.
\end{proof}
The two univariate distributions are due to Elizalde et al.~\cite[Theorems~2.13 and~2.14]{ERZ}. The argument above supplies a binomial-moment proof and retains the descent and endpoint refinements. Finding a direct bijection preserving these statistics remains an interesting problem; compare~\cite[Problem~4.1]{ERZ}.

\subsection{Connections with the OEIS}\label{sec:oeis}
{\emergencystretch=1.5em Under~\eqref{eq:dyck}, each occurrence of $B_{59}$ corresponds to a nonfinal down-run of length one, or equivalently a factor $UDU$. These factors have the distribution triangle \href{https://oeis.org/A091869}{A091869}, with entry $\binom{n-1}{k}M_{n-1-k}$ for semilength $n\geq1$ and $0\leq k<n$, where $M_j$ is the Motzkin number \href{https://oeis.org/A001006}{A001006}. At $q=0$, \eqref{eq:bonds} substitutes $z/(1+z)$ for $z$ in the Catalan series, giving $C\!\left(z/(1+z)\right)=1+zM$, where $M$ is the Motzkin generating function. Indeed, the Catalan equation yields $M=1+zM+z^2M^2$. Substituting $z/(1-qz)$ for $z$ then gives the full triangle. Callan~\cite{Callan} and Sun~\cite{Sun} studied this Dyck-path distribution. Baril~\cite[Theorems 2 and 3]{Baril} obtained the enumeration for $B_{186}$ through the complementary statistic of rising successions on $\Av(321)$.\par}

For the last Wilf comparison, between $B_{114}=\vcenter{\hbox{\mesh{1}{114}}}$ and $B_{181}=\vcenter{\hbox{\mesh{1}{181}}}$, \eqref{eq:lastwilf} gives $[z^{n-3}]C^4$ avoiders at length $n\geq3$. Thus the common avoidance sequence from length three is the fourth Catalan convolution \href{https://oeis.org/A002057}{A002057}, which counts ordered quadruples of Dyck paths with total semilength $n-3$.

The pattern $B_{335}=\vcenter{\hbox{\mesh{1}{335}}}$ gives a Fibonacci example. The shaded cells require the upper entry to be the first entry $a$ and the lower entry to be $1$. This pair is an occurrence exactly when $a>1$ and all entries to the right of $1$ are below $a$. A nonempty avoider either starts with $1$, forcing a decreasing suffix, or starts with $a>1$ and has $a+1$ after $1$, since the entries above $a$ appear in decreasing order.

In the latter case let $r=a-2$, $s=n-a-1$, and choose $\ell$ of the $r$ values between $1$ and $a$ to precede $1$. They must appear in decreasing order because $a+1$ is to their right. If $h$ of the $s$ values above $a+1$ precede $1$, they are the $h$ largest such values and likewise appear in decreasing order. Any shuffle of these two strings between $a$ and $1$, followed by the remaining entries in decreasing order after $1$, is a $123$-avoider. The contribution for fixed $r,s,\ell,h$ is therefore $\binom r\ell\binom{\ell+h}{\ell}z^{r+s+3}$. Summing first over $r\geq\ell$ and $s\geq h$, and then over $h\geq0$, gives $z^{\ell+3}/(1-z)^{2\ell+3}$. Summing over $\ell\geq0$ and adding the decreasing suffix case and the empty permutation gives
\[
 F_{B_{335}}(z,0)
 =\frac{1}{1-z}+\frac{z^3}{(1-z)(1-3z+z^2)}
 =\frac{1-2z-z^2}{1-3z+z^2}.
\]
For $n\geq2$ this counts $f_{2n-3}$ avoiders, where $f_0=0$ and $f_1=1$ are the initial Fibonacci numbers. This is the odd-index Fibonacci sequence \href{https://oeis.org/A001519}{A001519}. The selected pair is unique, so the full occurrence series is $C+(q-1)(C-F_{B_{335}}(z,0))$.

\section*{Acknowledgments}
The first author is supported by National Natural Science Foundation of China (No.~12671393). The work of the fourth author was partially supported by the research project of Sobolev Institute of Mathematics SB RAS (FWNF-2026-0021).

\section*{Declaration of generative AI and AI-assisted technologies}
During the preparation of this work, the authors used generative AI tools
to assist with the formulation of some
statements and proofs, to check mathematical arguments, and to improve
the language and presentation of the manuscript. The authors take full
responsibility for the results, proofs, references and final text.

\begingroup\footnotesize
\setlength{\parskip}{0pt}

\endgroup

\appendix
\section{The equidistribution classes}\label{app:distribution}
The group $G=\{1,i,rc,rci\}$ is used throughout this table. For increasing patterns, an encoding $m$ represents all $G$-images of $A_m$ and all patterns obtained by adding any subset of the diagonal cells (discussed in Lemma~\ref{lem:forced}). For decreasing patterns, an encoding $m$ represents all $G$-images of $B_m$. Every displayed encoding is the least in its reduced $G$-orbit. The union of these represented sets is the complete class, so both orientations and all $1024$ patterns are specified without ambiguity. The column $v(p)$ gives the exact separating vector~\eqref{eq:distcert}, evaluated at $q=3$.

\begingroup\scriptsize
\setlength{\tabcolsep}{2pt}
\setlength{\LTcapwidth}{\textwidth}
\renewcommand{\arraystretch}{1.05}
\newcommand{\repmesh}[2]{%
  \raisebox{0pt}[\height][\dimexpr\depth+.2mm\relax]{%
    \ensuremath{\vcenter{\hbox{\mesh[.6]{#1}{#2}}}}}}
\newcommand{\orbitencodings}[2]{%
  \raisebox{0pt}[\height][\dimexpr\depth+.2mm\relax]{%
    \ensuremath{\vcenter{\hbox{\shortstack[l]{$#1$\\$#2$}}}}}}
\begin{longtable}{@{}r r c l@{\hspace{1pt}}l | r r c l@{\hspace{1pt}}l@{}}
\caption{The $162$ equidistribution classes. \emph{Rep.}\ denotes a representative pattern.}\label{tab:distribution}\\
\toprule
Class & Size & Rep. & Orbit encodings & $v(p)$ & Class & Size & Rep. & Orbit encodings & $v(p)$\\
\midrule\endfirsthead
\toprule
Class & Size & Rep. & Orbit encodings & $v(p)$ & Class & Size & Rep. & Orbit encodings & $v(p)$\\
\midrule\endhead
\bottomrule\endfoot
\D{1}&8&\repmesh{0}{0}&$A{:}0$&$(25,244,3658,86920)$ &
\D{2}&46&\repmesh{0}{2}&\orbitencodings{A{:}2}{B{:}15{,}27{,}45{,}57}&$(19,100,562,3304)$\\[.35mm]
\D{3}&16&\repmesh{0}{4}&$A{:}4$&$(23,182,2144,41322)$ &
\D{4}&50&\repmesh{0}{6}&\orbitencodings{A{:}6{,}10}{B{:}283}&$(17,74,326,1446)$\\[.35mm]
\D{5}&32&\repmesh{0}{12}&$A{:}12$&$(17,68,260,966)$ &
\D{6}&32&\repmesh{0}{14}&$A{:}14$&$(15,54,190,660)$\\[.35mm]
\D{7}&16&\repmesh{0}{34}&$A{:}34$&$(13,46,166,610)$ &
\D{8}&56&\repmesh{0}{38}&\orbitencodings{A{:}38{,}44}{B{:}63{,}317}&$(11,32,98,312)$\\[.35mm]
\D{9}&16&\repmesh{0}{40}&$A{:}40$&$(13,52,214,928)$ &
\D{10}&32&\repmesh{0}{42}&$A{:}42$&$(11,36,118,400)$\\[.35mm]
\D{11}&44&\repmesh{0}{46}&\orbitencodings{A{:}46}{B{:}191{,}319{,}367}&$(9,24,70,216)$ &
\D{12}&8&\repmesh{0}{68}&$A{:}68$&$(21,150,1698,33764)$\\[.35mm]
\D{13}&32&\repmesh{0}{70}&$A{:}70$&$(15,52,172,554)$ &
\D{14}&16&\repmesh{0}{78}&$A{:}78$&$(13,40,122,374)$\\[.35mm]
\D{15}&16&\repmesh{0}{98}&$A{:}98$&$(11,28,74,210)$ &
\D{16}&22&\repmesh{0}{102}&\orbitencodings{A{:}102}{B{:}127{,}351}&$(9,20,50,142)$\\[.35mm]
\D{17}&36&\repmesh{0}{106}&\orbitencodings{A{:}106}{B{:}379}&$(9,22,60,178)$ &
\D{18}&18&\repmesh{0}{108}&\orbitencodings{A{:}108}{B{:}381}&$(9,22,58,164)$\\[.35mm]
\D{19}&38&\repmesh{0}{110}&\orbitencodings{A{:}110}{B{:}255{,}383}&$(7,16,44,134)$ &
\D{20}&8&\repmesh{0}{170}&$A{:}170$&$(9,28,82,260)$\\[.35mm]
\D{21}&19&\repmesh{0}{174}&\orbitencodings{A{:}174}{B{:}447{,}495}&$(7,18,52,160)$ &
\D{22}&9&\repmesh{0}{238}&\orbitencodings{A{:}238}{B{:}511}&$(5,14,42,132)$\\[.35mm]
\D{23}&1&\repmesh{1}{0}&$B{:}0$&$(51,1980,231498,81280584)$ &
\D{24}&2&\repmesh{1}{1}&$B{:}1$&$(49,1804,199282,66043048)$\\[.35mm]
\D{25}&4&\repmesh{1}{2}&$B{:}2$&$(45,1368,116640,28923318)$ &
\D{26}&4&\repmesh{1}{3}&$B{:}3$&$(43,1270,107176,26505304)$\\[.35mm]
\D{27}&2&\repmesh{1}{4}&$B{:}4$&$(33,432,8046,187272)$ &
\D{28}&4&\repmesh{1}{5}&$B{:}5$&$(31,364,6124,133492)$\\[.35mm]
\D{29}&8&\repmesh{1}{6}&$B{:}6{,}18$&$(27,216,1890,17496)$ &
\D{30}&4&\repmesh{1}{7}&$B{:}7$&$(25,190,1606,14506)$\\[.35mm]
\D{31}&2&\repmesh{1}{10}&$B{:}10$&$(39,954,68232,15358950)$ &
\D{32}&2&\repmesh{1}{11}&$B{:}11$&$(37,910,66910,15272488)$\\[.35mm]
\D{33}&4&\repmesh{1}{12}&$B{:}12$&$(27,246,2622,30558)$ &
\D{34}&4&\repmesh{1}{13}&$B{:}13$&$(25,208,2092,23794)$\\[.35mm]
\D{35}&4&\repmesh{1}{14}&$B{:}14$&$(21,120,708,4266)$ &
\D{36}&1&\repmesh{1}{16}&$B{:}16$&$(33,432,6750,114372)$\\[.35mm]
\D{37}&2&\repmesh{1}{17}&$B{:}17$&$(31,346,4306,55678)$ &
\D{38}&4&\repmesh{1}{19}&$B{:}19$&$(25,172,1282,10024)$\\[.35mm]
\D{39}&2&\repmesh{1}{20}&$B{:}20$&$(27,210,876,3216)$ &
\D{40}&4&\repmesh{1}{21}&$B{:}21$&$(25,160,562,1882)$\\[.35mm]
\D{41}&4&\repmesh{1}{22}&$B{:}22$&$(21,90,354,1272)$ &
\D{42}&4&\repmesh{1}{23}&$B{:}23$&$(19,70,238,796)$\\[.35mm]
\D{43}&2&\repmesh{1}{26}&$B{:}26$&$(21,126,804,5328)$ &
\D{44}&8&\repmesh{1}{28}&$B{:}28{,}70$&$(21,84,282,924)$\\[.35mm]
\D{45}&4&\repmesh{1}{29}&$B{:}29$&$(19,64,208,682)$ &
\D{46}&4&\repmesh{1}{30}&$B{:}30$&$(15,54,174,558)$\\[.35mm]
\D{47}&14&\repmesh{1}{31}&$B{:}31{,}79{,}109{,}121$&$(13,40,124,394)$ &
\D{48}&4&\repmesh{1}{33}&$B{:}33$&$(43,1252,104080,25502830)$\\[.35mm]
\D{49}&2&\repmesh{1}{34}&$B{:}34$&$(43,1240,102346,25002472)$ &
\D{50}&4&\repmesh{1}{35}&$B{:}35$&$(41,1150,94074,22924578)$\\[.35mm]
\D{51}&4&\repmesh{1}{37}&$B{:}37$&$(25,184,1504,13228)$ &
\D{52}&2&\repmesh{1}{38}&$B{:}38$&$(25,176,1358,11384)$\\[.35mm]
\D{53}&4&\repmesh{1}{39}&$B{:}39$&$(23,158,1238,10674)$ &
\D{54}&2&\repmesh{1}{40}&$B{:}40$&$(39,960,68256,15265476)$\\[.35mm]
\D{55}&4&\repmesh{1}{41}&$B{:}41$&$(37,898,65380,14975254)$ &
\D{56}&4&\repmesh{1}{42}&$B{:}42$&$(37,878,63792,14767524)$\\[.35mm]
\D{57}&4&\repmesh{1}{43}&$B{:}43$&$(35,838,62670,14693322)$ &
\D{58}&4&\repmesh{1}{44}&$B{:}44$&$(21,126,804,5280)$\\[.35mm]
\D{59}&4&\repmesh{1}{46}&$B{:}46$&$(19,96,498,2644)$ &
\D{60}&4&\repmesh{1}{47}&$B{:}47$&$(17,80,404,2154)$\\[.35mm]
\D{61}&4&\repmesh{1}{49}&$B{:}49$&$(25,166,1138,7954)$ &
\D{62}&2&\repmesh{1}{50}&$B{:}50$&$(25,160,1006,6340)$\\[.35mm]
\D{63}&4&\repmesh{1}{51}&$B{:}51$&$(23,124,654,3468)$ &
\D{64}&4&\repmesh{1}{53}&$B{:}53$&$(19,68,236,782)$\\[.35mm]
\D{65}&2&\repmesh{1}{54}&$B{:}54$&$(19,62,200,656)$ &
\D{66}&4&\repmesh{1}{55}&$B{:}55$&$(17,50,152,480)$\\[.35mm]
\D{67}&2&\repmesh{1}{56}&$B{:}56$&$(21,132,918,6768)$ &
\D{68}&4&\repmesh{1}{58}&$B{:}58$&$(19,98,528,2928)$\\[.35mm]
\D{69}&5&\repmesh{1}{59}&$B{:}59{,}186$&$(17,76,354,1704)$ &
\D{70}&4&\repmesh{1}{60}&$B{:}60$&$(15,60,204,678)$\\[.35mm]
\D{71}&4&\repmesh{1}{61}&$B{:}61$&$(13,44,146,488)$ &
\D{72}&4&\repmesh{1}{62}&$B{:}62$&$(13,42,132,424)$\\[.35mm]
\D{73}&1&\repmesh{1}{68}&$B{:}68$&$(27,210,984,4008)$ &
\D{74}&2&\repmesh{1}{69}&$B{:}69$&$(25,166,772,3214)$\\[.35mm]
\D{75}&4&\repmesh{1}{71}&$B{:}71$&$(19,70,244,838)$ &
\D{76}&2&\repmesh{1}{78}&$B{:}78$&$(15,48,138,414)$\\[.35mm]
\D{77}&1&\repmesh{1}{84}&$B{:}84$&$(25,162,178,340)$ &
\D{78}&2&\repmesh{1}{85}&$B{:}85$&$(23,120,142,288)$\\[.35mm]
\D{79}&4&\repmesh{1}{86}&$B{:}86$&$(19,52,94,216)$ &
\D{80}&4&\repmesh{1}{87}&$B{:}87$&$(17,40,88,208)$\\[.35mm]
\D{81}&2&\repmesh{1}{94}&$B{:}94$&$(13,32,64,164)$ &
\D{82}&2&\repmesh{1}{95}&$B{:}95$&$(11,26,62,162)$\\[.35mm]
\D{83}&4&\repmesh{1}{97}&$B{:}97$&$(25,202,1912,20278)$ &
\D{84}&2&\repmesh{1}{98}&$B{:}98$&$(25,204,1834,16872)$\\[.35mm]
\D{85}&4&\repmesh{1}{99}&$B{:}99$&$(23,170,1428,12648)$ &
\D{86}&4&\repmesh{1}{101}&$B{:}101$&$(19,64,214,730)$\\[.35mm]
\D{87}&2&\repmesh{1}{102}&$B{:}102$&$(19,58,160,456)$ &
\D{88}&4&\repmesh{1}{103}&$B{:}103$&$(17,48,138,414)$\\[.35mm]
\D{89}&4&\repmesh{1}{105}&$B{:}105$&$(19,100,556,3202)$ &
\D{90}&4&\repmesh{1}{106}&$B{:}106$&$(19,94,462,2226)$\\[.35mm]
\D{91}&4&\repmesh{1}{107}&$B{:}107$&$(17,74,324,1416)$ &
\D{92}&2&\repmesh{1}{108}&$B{:}108$&$(15,54,162,480)$\\[.35mm]
\D{93}&4&\repmesh{1}{110}&$B{:}110$&$(13,38,98,266)$ &
\D{94}&4&\repmesh{1}{111}&$B{:}111$&$(11,30,84,246)$\\[.35mm]
\D{95}&4&\repmesh{1}{113}&$B{:}113$&$(19,58,172,526)$ &
\D{96}&2&\repmesh{1}{114}&$B{:}114$&$(19,58,164,480)$\\[.35mm]
\D{97}&4&\repmesh{1}{115}&$B{:}115$&$(17,42,110,314)$ &
\D{98}&4&\repmesh{1}{117}&$B{:}117$&$(17,34,74,184)$\\[.35mm]
\D{99}&2&\repmesh{1}{118}&$B{:}118$&$(17,30,58,152)$ &
\D{100}&4&\repmesh{1}{119}&$B{:}119$&$(15,22,52,144)$\\[.35mm]
\D{101}&4&\repmesh{1}{122}&$B{:}122$&$(13,44,128,384)$ &
\D{102}&8&\repmesh{1}{123}&$B{:}123{,}287$&$(11,30,86,260)$\\[.35mm]
\D{103}&2&\repmesh{1}{124}&$B{:}124$&$(13,38,70,180)$ &
\D{104}&4&\repmesh{1}{125}&$B{:}125$&$(11,26,64,172)$\\[.35mm]
\D{105}&4&\repmesh{1}{126}&$B{:}126$&$(11,26,52,144)$ &
\D{106}&2&\repmesh{1}{161}&$B{:}161$&$(37,882,64140,14816662)$\\[.35mm]
\D{107}&4&\repmesh{1}{163}&$B{:}163$&$(35,824,61504,14531418)$ &
\D{108}&4&\repmesh{1}{165}&$B{:}165$&$(19,96,506,2778)$\\[.35mm]
\D{109}&4&\repmesh{1}{167}&$B{:}167$&$(17,78,382,1994)$ &
\D{110}&1&\repmesh{1}{170}&$B{:}170$&$(35,816,61002,14480860)$\\[.35mm]
\D{111}&2&\repmesh{1}{171}&$B{:}171$&$(33,780,60048,14414954)$ &
\D{112}&4&\repmesh{1}{173}&$B{:}173$&$(17,72,300,1230)$\\[.35mm]
\D{113}&2&\repmesh{1}{174}&$B{:}174$&$(17,72,298,1204)$ &
\D{114}&4&\repmesh{1}{175}&$B{:}175$&$(15,56,208,770)$\\[.35mm]
\D{115}&2&\repmesh{1}{177}&$B{:}177$&$(19,96,496,2590)$ &
\D{116}&4&\repmesh{1}{179}&$B{:}179$&$(17,74,328,1476)$\\[.35mm]
\D{117}&4&\repmesh{1}{181}&$B{:}181$&$(13,40,116,348)$ &
\D{118}&4&\repmesh{1}{183}&$B{:}183$&$(11,30,88,272)$\\[.35mm]
\D{119}&2&\repmesh{1}{187}&$B{:}187$&$(15,58,232,956)$ &
\D{120}&4&\repmesh{1}{189}&$B{:}189$&$(11,32,86,250)$\\[.35mm]
\D{121}&2&\repmesh{1}{190}&$B{:}190$&$(11,34,100,308)$ &
\D{122}&2&\repmesh{1}{229}&$B{:}229$&$(13,36,106,336)$\\[.35mm]
\D{123}&4&\repmesh{1}{231}&$B{:}231$&$(11,28,76,224)$ &
\D{124}&1&\repmesh{1}{238}&$B{:}238$&$(11,30,72,188)$\\[.35mm]
\D{125}&2&\repmesh{1}{239}&$B{:}239$&$(9,22,58,168)$ &
\D{126}&2&\repmesh{1}{245}&$B{:}245$&$(11,22,52,144)$\\[.35mm]
\D{127}&4&\repmesh{1}{247}&$B{:}247$&$(9,18,46,136)$ &
\D{128}&1&\repmesh{1}{254}&$B{:}254$&$(9,22,46,136)$\\[.35mm]
\D{129}&1&\repmesh{1}{257}&$B{:}257$&$(47,1656,175066,55521932)$ &
\D{130}&4&\repmesh{1}{259}&$B{:}259$&$(41,1162,95708,23388160)$\\[.35mm]
\D{131}&2&\repmesh{1}{261}&$B{:}261$&$(29,324,5278,113288)$ &
\D{132}&4&\repmesh{1}{263}&$B{:}263$&$(23,166,1364,12118)$\\[.35mm]
\D{133}&2&\repmesh{1}{267}&$B{:}267$&$(35,842,63010,14741644)$ &
\D{134}&4&\repmesh{1}{269}&$B{:}269$&$(23,172,1562,16342)$\\[.35mm]
\D{135}&4&\repmesh{1}{271}&$B{:}271$&$(17,80,412,2272)$ &
\D{136}&1&\repmesh{1}{273}&$B{:}273$&$(29,288,3070,33644)$\\[.35mm]
\D{137}&4&\repmesh{1}{275}&$B{:}275$&$(23,130,758,4450)$ &
\D{138}&2&\repmesh{1}{277}&$B{:}277$&$(23,138,436,1372)$\\[.35mm]
\D{139}&4&\repmesh{1}{279}&$B{:}279$&$(17,56,176,558)$ &
\D{140}&4&\repmesh{1}{285}&$B{:}285$&$(17,46,134,412)$\\[.35mm]
\D{141}&2&\repmesh{1}{291}&$B{:}291$&$(39,1064,86250,20959968)$ &
\D{142}&2&\repmesh{1}{295}&$B{:}295$&$(21,144,1162,10296)$\\[.35mm]
\D{143}&2&\repmesh{1}{297}&$B{:}297$&$(35,844,62960,14718880)$ &
\D{144}&4&\repmesh{1}{299}&$B{:}299$&$(33,788,60534,14464320)$\\[.35mm]
\D{145}&4&\repmesh{1}{301}&$B{:}301$&$(17,82,434,2446)$ &
\D{146}&4&\repmesh{1}{303}&$B{:}303$&$(15,66,328,1776)$\\[.35mm]
\D{147}&2&\repmesh{1}{307}&$B{:}307$&$(21,92,390,1668)$ &
\D{148}&4&\repmesh{1}{311}&$B{:}311{,}359$&$(15,42,124,384)$\\[.35mm]
\D{149}&2&\repmesh{1}{313}&$B{:}313$&$(17,76,350,1648)$ &
\D{150}&8&\repmesh{1}{315}&$B{:}315{,}363$&$(15,56,210,792)$\\[.35mm]
\D{151}&1&\repmesh{1}{325}&$B{:}325$&$(23,150,664,2732)$ &
\D{152}&4&\repmesh{1}{327}&$B{:}327$&$(17,58,200,700)$\\[.35mm]
\D{153}&2&\repmesh{1}{335}&$B{:}335$&$(11,32,100,328)$ &
\D{154}&1&\repmesh{1}{341}&$B{:}341$&$(21,106,106,236)$\\[.35mm]
\D{155}&4&\repmesh{1}{343}&$B{:}343$&$(15,30,68,176)$ &
\D{156}&2&\repmesh{1}{355}&$B{:}355$&$(21,140,1098,9384)$\\[.35mm]
\D{157}&2&\repmesh{1}{365}&$B{:}365$&$(11,34,110,364)$ &
\D{158}&2&\repmesh{1}{371}&$B{:}371$&$(15,30,76,216)$\\[.35mm]
\D{159}&2&\repmesh{1}{375}&$B{:}375$&$(13,18,46,136)$ &
\D{160}&1&\repmesh{1}{427}&$B{:}427$&$(31,748,59206,14352928)$\\[.35mm]
\D{161}&2&\repmesh{1}{431}&$B{:}431$&$(13,44,154,552)$ &
\D{162}&1&\repmesh{1}{443}&$B{:}443$&$(13,44,150,516)$\\[.35mm]
\end{longtable}
\endgroup

\section{The Wilf-equivalence classes}\label{app:wilf}
In each half of Table~\ref{tab:wilf}, each row is the union of the distribution classes listed in its third column. A range such as $a$--$b$ means every distribution class from $\mathrm D_a$ to $\mathrm D_b$, inclusive. The size counts individual mesh patterns. The final column gives the exact separation vector~\eqref{eq:wilfcert}. The three additional bridges join the pairs $A_0=\vcenter{\hbox{\mesh{0}{0}}},B_{34}=\vcenter{\hbox{\mesh{1}{34}}}$ in $\mathrm W_1$, $B_{38}=\vcenter{\hbox{\mesh{1}{38}}},B_{53}=\vcenter{\hbox{\mesh{1}{53}}}$ in $\mathrm W_{16}$, and $B_{114},B_{181}$ in $\mathrm W_{31}$.

\begingroup
\footnotesize
\setlength{\tabcolsep}{2pt}
\renewcommand{\arraystretch}{1.05}
\begin{longtable}{@{}rr>{\raggedright\arraybackslash}p{30mm}l@{\hspace{2mm}}|@{\hspace{2mm}}rr>{\raggedright\arraybackslash}p{30mm}l@{}}
\caption{The $72$ Wilf-equivalence classes.}\label{tab:wilf}\\
\hline
Class & Size & $\mathrm D$-indices & $w(p)$ & Class & Size & $\mathrm D$-indices & $w(p)$\\
\hline
\endfirsthead
\multicolumn{8}{c}{Table~\thetable\ (continued)}\\
\hline
Class & Size & $\mathrm D$-indices & $w(p)$ & Class & Size & $\mathrm D$-indices & $w(p)$\\
\hline
\endhead
\hline\endfoot
\W{1}&180&1--2,\allowbreak\ 7,\allowbreak\ 9,\allowbreak\ 24,\allowbreak\ 26,\allowbreak\ 28,\allowbreak\ 30,\allowbreak\ 32,\allowbreak\ 34,\allowbreak\ 37--38,\allowbreak\ 40,\allowbreak\ 42,\allowbreak\ 45,\allowbreak\ 47--49,\allowbreak\ 51,\allowbreak\ 55,\allowbreak\ 61--62,\allowbreak\ 74--75,\allowbreak\ 83,\allowbreak\ 86,\allowbreak\ 89,\allowbreak\ 95&$(1,1,1,1,1)$ & \W{37}&2&103&$(1,8,28,108,387)$\\
\W{2}&170&3--5,\allowbreak\ 8,\allowbreak\ 53,\allowbreak\ 60,\allowbreak\ 66,\allowbreak\ 139&$(2,5,14,42,132)$ & \W{38}&4&104&$(2,8,31,112,392)$\\
\W{3}&86&6,\allowbreak\ 11,\allowbreak\ 142,\allowbreak\ 146,\allowbreak\ 148&$(3,9,28,90,297)$ & \W{39}&4&105&$(2,11,37,126,422)$\\
\W{4}&32&10&$(2,6,19,61,200)$ & \W{40}&2&106&$(1,3,6,13,28)$\\
\W{5}&8&12&$(3,9,30,104,365)$ & \W{41}&8&107,\allowbreak\ 116&$(2,5,13,36,103)$\\
\W{6}&50&13,\allowbreak\ 18&$(3,10,34,116,397)$ & \W{42}&4&108&$(1,3,8,21,55)$\\
\W{7}&54&14,\allowbreak\ 19&$(4,13,41,131,428)$ & \W{43}&8&109,\allowbreak\ 118&$(2,6,19,62,207)$\\
\W{8}&16&15&$(2,7,26,93,325)$ & \W{44}&1&110&$(2,3,9,16,48)$\\
\W{9}&22&16&$(3,11,38,127,423)$ & \W{45}&2&111&$(3,6,18,47,139)$\\
\W{10}&36&17&$(3,10,33,109,364)$ & \W{46}&4&112&$(2,6,18,57,186)$\\
\W{11}&8&20&$(3,10,31,98,321)$ & \W{47}&2&113&$(2,6,19,61,202)$\\
\W{12}&19&21&$(4,12,37,118,387)$ & \W{48}&4&114&$(3,8,25,80,264)$\\
\W{13}&9&22&$(5,14,42,132,429)$ & \W{49}&2&115&$(1,3,7,19,53)$\\
\W{14}&63&23,\allowbreak\ 25,\allowbreak\ 27,\allowbreak\ 29,\allowbreak\ 31,\allowbreak\ 33,\allowbreak\ 35--36,\allowbreak\ 39,\allowbreak\ 41,\allowbreak\ 43--44,\allowbreak\ 46,\allowbreak\ 54,\allowbreak\ 58,\allowbreak\ 67,\allowbreak\ 70,\allowbreak\ 73,\allowbreak\ 76,\allowbreak\ 92&$(0,0,0,0,0)$ & \W{50}&2&119&$(3,7,19,53,153)$\\
\W{15}&17&50,\allowbreak\ 57,\allowbreak\ 63,\allowbreak\ 69&$(2,4,9,21,51)$ & \W{51}&4&120&$(2,8,26,85,283)$\\
\W{16}&12&52,\allowbreak\ 64--65,\allowbreak\ 71&$(1,2,5,14,42)$ & \W{52}&2&121&$(2,7,22,71,235)$\\
\W{17}&8&56,\allowbreak\ 68&$(1,2,3,6,11)$ & \W{53}&2&122&$(1,3,10,30,84)$\\
\W{18}&8&59,\allowbreak\ 72&$(1,3,9,28,90)$ & \W{54}&4&123&$(2,7,25,86,292)$\\
\W{19}&1&77&$(1,6,22,91,349)$ & \W{55}&1&124&$(2,9,33,113,381)$\\
\W{20}&2&78&$(2,6,25,96,357)$ & \W{56}&2&125&$(3,10,34,114,382)$\\
\W{21}&4&79&$(1,7,25,102,377)$ & \W{57}&2&126&$(2,10,37,126,422)$\\
\W{22}&4&80&$(2,7,28,106,382)$ & \W{58}&4&127&$(3,12,40,130,427)$\\
\W{23}&2&81&$(1,8,31,116,407)$ & \W{59}&1&128&$(3,13,40,130,427)$\\
\W{24}&2&82&$(2,8,32,117,408)$ & \W{60}&5&129,\allowbreak\ 131,\allowbreak\ 136,\allowbreak\ 151&$(2,3,4,5,6)$\\
\W{25}&2&84&$(1,3,10,33,111)$ & \W{61}&30&130,\allowbreak\ 132,\allowbreak\ 134,\allowbreak\ 137,\allowbreak\ 143,\allowbreak\ 145,\allowbreak\ 149,\allowbreak\ 152,\allowbreak\ 157&$(2,4,8,16,32)$\\
\W{26}&8&85,\allowbreak\ 91&$(2,5,15,48,159)$ & \W{62}&8&133,\allowbreak\ 135,\allowbreak\ 153&$(2,5,13,34,89)$\\
\W{27}&2&87&$(1,4,16,63,239)$ & \W{63}&2&138&$(2,3,7,19,56)$\\
\W{28}&8&88,\allowbreak\ 94&$(2,6,21,75,266)$ & \W{64}&4&140&$(2,4,11,34,110)$\\
\W{29}&4&90&$(1,4,12,39,129)$ & \W{65}&18&141,\allowbreak\ 144,\allowbreak\ 147,\allowbreak\ 150,\allowbreak\ 156&$(3,8,24,75,243)$\\
\W{30}&4&93&$(1,5,20,74,265)$ & \W{66}&1&154&$(3,7,28,101,365)$\\
\W{31}&6&96,\allowbreak\ 117&$(1,4,14,48,165)$ & \W{67}&4&155&$(3,9,32,113,393)$\\
\W{32}&12&97,\allowbreak\ 102&$(2,6,20,68,233)$ & \W{68}&2&158&$(3,9,31,105,355)$\\
\W{33}&4&98&$(2,7,29,109,388)$ & \W{69}&2&159&$(4,12,40,130,427)$\\
\W{34}&2&99&$(2,9,34,122,417)$ & \W{70}&1&160&$(4,10,31,97,316)$\\
\W{35}&4&100&$(3,10,37,126,422)$ & \W{71}&2&161&$(4,11,34,108,354)$\\
\W{36}&4&101&$(1,5,17,57,193)$ & \W{72}&1&162&$(4,11,33,105,343)$\\
\end{longtable}
\endgroup

\section{Catalogue of shadings}\label{app:catalogue}
Table~\ref{tab:shadings} shows all $512$ shadings in order of their encodings.
The diagram numbered $m$ gives the shaded cells of both $A_m$ and $B_m$.
To obtain the corresponding mesh patterns, place the two points on the
rising diagonal for $A_m$ and on the falling diagonal for $B_m$.

\begingroup\scriptsize
\setlength{\tabcolsep}{6pt}
\newcommand{\shadingentry}[2]{%
  \number\numexpr#1+#2\relax &
  \raisebox{0pt}[\height][\dimexpr\depth+.28mm\relax]{%
    \ensuremath{\vcenter{\hbox{%
      \begin{tikzpicture}[x=1.3mm,y=1.3mm]
        \meshgrid{\number\numexpr#1+#2\relax}
      \end{tikzpicture}}}}}}
\newcommand{\shadingrow}[1]{%
  \shadingentry{#1}{0} & \shadingentry{#1}{1} & \shadingentry{#1}{2} & \shadingentry{#1}{3} &
  \shadingentry{#1}{4} & \shadingentry{#1}{5} & \shadingentry{#1}{6} & \shadingentry{#1}{7} &
  \shadingentry{#1}{8} & \shadingentry{#1}{9} & \shadingentry{#1}{10} & \shadingentry{#1}{11}\\[.35mm]}
\begin{longtable}{@{}*{6}{r@{\hspace{2pt}}c}|*{6}{r@{\hspace{2pt}}c}@{}}
\caption{Shadings of mesh patterns of length two, with their encodings.}\label{tab:shadings}\\
\toprule\endfirsthead
\toprule\endhead
\bottomrule\endfoot
\shadingrow{0}
\shadingrow{12}
\shadingrow{24}
\shadingrow{36}
\shadingrow{48}
\shadingrow{60}
\shadingrow{72}
\shadingrow{84}
\shadingrow{96}
\shadingrow{108}
\shadingrow{120}
\shadingrow{132}
\shadingrow{144}
\shadingrow{156}
\shadingrow{168}
\shadingrow{180}
\shadingrow{192}
\shadingrow{204}
\shadingrow{216}
\shadingrow{228}
\shadingrow{240}
\shadingrow{252}
\shadingrow{264}
\shadingrow{276}
\shadingrow{288}
\shadingrow{300}
\shadingrow{312}
\shadingrow{324}
\shadingrow{336}
\shadingrow{348}
\shadingrow{360}
\shadingrow{372}
\shadingrow{384}
\shadingrow{396}
\shadingrow{408}
\shadingrow{420}
\shadingrow{432}
\shadingrow{444}
\shadingrow{456}
\shadingrow{468}
\shadingrow{480}
\shadingrow{492}
\shadingentry{504}{0} & \shadingentry{504}{1} & \shadingentry{504}{2} & \shadingentry{504}{3} &
\shadingentry{504}{4} & \shadingentry{504}{5} & \shadingentry{504}{6} & \shadingentry{504}{7}\\
\end{longtable}
\endgroup

\section{Orbits of length-two mesh patterns under $G$}\label{app:orbits}
For each block $S$ of encodings in Table~\ref{tab:orbits}, the sets
$\{A_m:m\in S\}$ and $\{B_m:m\in S\}$ are two distinct $G$-orbits.
The $168$ blocks are ordered by their least encoding.

\begingroup\footnotesize
\setlength{\tabcolsep}{4pt}
\begin{longtable}{|c|c|c|c|}\hline
0 & 1, 256 & 2, 8, 32, 128 & 3, 9, 288, 384\\ \hline
4, 64 & 5, 65, 260, 320 & 6, 36, 72, 192 & 7, 73, 292, 448\\ \hline
10, 160 & 11, 416 & 12, 66, 96, 132 & 13, 67, 352, 388\\ \hline
14, 74, 164, 224 & 15, 75, 420, 480 & 16 & 17, 272\\ \hline
18, 24, 48, 144 & 19, 25, 304, 400 & 20, 80 & 21, 81, 276, 336\\ \hline
22, 52, 88, 208 & 23, 89, 308, 464 & 26, 176 & 27, 432\\ \hline
28, 82, 112, 148 & 29, 83, 368, 404 & 30, 90, 180, 240 & 31, 91, 436, 496\\ \hline
33, 129, 258, 264 & 34, 136 & 35, 137, 290, 392 & 37, 193, 262, 328\\ \hline
38, 200 & 39, 201, 294, 456 & 40, 130 & 41, 131, 296, 386\\ \hline
42, 138, 162, 168 & 43, 139, 418, 424 & 44, 104, 134, 194 & 45, 195, 360, 390\\ \hline
46, 166, 202, 232 & 47, 203, 422, 488 & 49, 145, 274, 280 & 50, 152\\ \hline
51, 153, 306, 408 & 53, 209, 278, 344 & 54, 216 & 55, 217, 310, 472\\ \hline
56, 146 & 57, 147, 312, 402 & 58, 154, 178, 184 & 59, 155, 434, 440\\ \hline
60, 120, 150, 210 & 61, 211, 376, 406 & 62, 182, 218, 248 & 63, 219, 438, 504\\ \hline
68 & 69, 324 & 70, 76, 100, 196 & 71, 77, 356, 452\\ \hline
78, 228 & 79, 484 & 84 & 85, 340\\ \hline
86, 92, 116, 212 & 87, 93, 372, 468 & 94, 244 & 95, 500\\ \hline
97, 133, 268, 322 & 98, 140 & 99, 141, 354, 396 & 101, 197, 326, 332\\ \hline
102, 204 & 103, 205, 358, 460 & 105, 135, 300, 450 & 106, 142, 172, 226\\ \hline
107, 143, 428, 482 & 108, 198 & 109, 199, 364, 454 & 110, 206, 230, 236\\ \hline
111, 207, 486, 492 & 113, 149, 284, 338 & 114, 156 & 115, 157, 370, 412\\ \hline
117, 213, 342, 348 & 118, 220 & 119, 221, 374, 476 & 121, 151, 316, 466\\ \hline
122, 158, 188, 242 & 123, 159, 444, 498 & 124, 214 & 125, 215, 380, 470\\ \hline
126, 222, 246, 252 & 127, 223, 502, 508 & 161, 266 & 163, 169, 298, 394\\ \hline
165, 225, 270, 330 & 167, 233, 302, 458 & 170 & 171, 426\\ \hline
173, 227, 362, 398 & 174, 234 & 175, 235, 430, 490 & 177, 282\\ \hline
179, 185, 314, 410 & 181, 241, 286, 346 & 183, 249, 318, 474 & 186\\ \hline
187, 442 & 189, 243, 378, 414 & 190, 250 & 191, 251, 446, 506\\ \hline
229, 334 & 231, 237, 366, 462 & 238 & 239, 494\\ \hline
245, 350 & 247, 253, 382, 478 & 254 & 255, 510\\ \hline
257 & 259, 265, 289, 385 & 261, 321 & 263, 293, 329, 449\\ \hline
267, 417 & 269, 323, 353, 389 & 271, 331, 421, 481 & 273\\ \hline
275, 281, 305, 401 & 277, 337 & 279, 309, 345, 465 & 283, 433\\ \hline
285, 339, 369, 405 & 287, 347, 437, 497 & 291, 393 & 295, 457\\ \hline
297, 387 & 299, 395, 419, 425 & 301, 361, 391, 451 & 303, 423, 459, 489\\ \hline
307, 409 & 311, 473 & 313, 403 & 315, 411, 435, 441\\ \hline
317, 377, 407, 467 & 319, 439, 475, 505 & 325 & 327, 333, 357, 453\\ \hline
335, 485 & 341 & 343, 349, 373, 469 & 351, 501\\ \hline
355, 397 & 359, 461 & 363, 399, 429, 483 & 365, 455\\ \hline
367, 463, 487, 493 & 371, 413 & 375, 477 & 379, 415, 445, 499\\ \hline
381, 471 & 383, 479, 503, 509 & 427 & 431, 491\\ \hline
443 & 447, 507 & 495 & 511\\ \hline
\caption{The $336$ orbits under $G$, two per block.}\label{tab:orbits}\\
\end{longtable}
\endgroup

\end{document}